\documentclass[11pt,reqno]{amsart}
\usepackage[T1]{fontenc}
\usepackage{lmodern,amsmath,amssymb,mathtools,array}
\usepackage[paper=a4paper,textwidth=155mm,textheight=239mm,centering,headsep=6mm]{geometry}
\usepackage{microtype}
\DeclareMicrotypeSet[expansion]{bodytext}{encoding=T1,family=rm*,size=normalsize}
\UseMicrotypeSet[expansion]{bodytext}
\usepackage[dvipsnames]{xcolor}
\definecolor{ink}{RGB}{23,65,99}
\usepackage[colorlinks=true,linkcolor=ink,citecolor=ink,urlcolor=ink,bookmarksnumbered=true]{hyperref}
\usepackage{enumitem,booktabs}
\colorlet{sea}{ink}
\colorlet{rust}{black!72}
\colorlet{mist}{ink!6}
\colorlet{slate}{black!70}
\hypersetup{pdftitle={Isodiametric Inequalities via Coupled Geodesic Random Walks},pdfauthor={Mijia Lai and Guangzhi Sun},pdfsubject={Volume comparison, diagonal density and isodiametric inequalities}}
\newtheorem{theorem}{Theorem}[section]
\newtheorem{proposition}[theorem]{Proposition}

\newtheorem{lemma}[theorem]{Lemma}
\theoremstyle{definition}
\newtheorem{definition}[theorem]{Definition}

\theoremstyle{remark}\newtheorem{remark}[theorem]{Remark}

\numberwithin{equation}{section}

\newcommand{\doi}[1]{\href{https://doi.org/#1}{\nolinkurl{doi:#1}}}
\newcommand{\arx}[1]{\href{https://arxiv.org/abs/#1}{arXiv:#1}}
\title[Isodiametric Inequalities via Coupled Geodesic Random Walks]{Isodiametric Inequalities via Coupled Geodesic Random Walks}

\author{Mijia Lai}
\address{School of Mathematical Sciences, Shanghai Jiao Tong University}
\email{laimijia@sjtu.edu.cn}
\author{Guangzhi Sun}
\address{School of Mathematical Sciences, Shanghai Jiao Tong University}
\email{sunguangzhi@sjtu.edu.cn}
\date{}
\makeatletter
\@ifundefined{subjclassname@2020}{%
  \@namedef{subjclassname@2020}{\textup{2020} Mathematics Subject Classification}%
}{}
\makeatother
\begin{document}

\begin{abstract}
We study isodiametric inequalities on closed Riemannian manifolds with Ricci curvature bounded below. Our approach uses oppositely coupled geodesic random walks to obtain an averaged analogue of the second variation inequality for minimizing geodesics with fixed endpoints. Using a midpoint parametrization of minimizing geodesics, we establish a two-point Bishop--Gromov comparison theorem for the distribution of half the distance between the endpoints under every limiting occupation measure. Equality in the distance comparison at a single interior radius characterizes the round sphere and the standard real projective space. The resulting volume bound depends on the concentration of the limiting occupation measure near the diagonal. We express this diagonal density in terms of the mixed Hessian of the Green function and use Hodge theory to derive area--diameter inequalities for oriented surfaces of arbitrary genus. For every Ricci-flat metric $g$ on a K3 surface $N$, we prove the strict inequality $\operatorname{vol}(N,g)<(\pi^2/4)\operatorname{diam}(N,g)^4$, improving the classical Bishop--Gromov volume bound by a factor of two.
\end{abstract}
\maketitle

\section{Introduction}

A classical problem in comparison geometry is to determine the optimal upper bound for the volume of a closed Riemannian manifold of prescribed diameter under a lower bound on its Ricci curvature. We shall refer to such volume--diameter inequalities as \emph{isodiametric inequalities} for closed Riemannian manifolds.

Let $(N^n,g)$ be a closed connected Riemannian manifold of dimension $n\geq2$ satisfying $\operatorname{Ric}_g\geq(n-1)\kappa g$. Write $V=\operatorname{vol}(N,g)$ and $D=\operatorname{diam}(N,g)$, and denote by $V_\kappa(r)$ the volume of a geodesic ball of radius $r$ in the simply connected $n$-dimensional space form of constant sectional curvature $\kappa$. The classical Bishop--Gromov volume comparison theorem gives
\begin{equation}\label{eq:intro-BG}
V\leq V_\kappa(D).
\end{equation}

When $\kappa>0$, the Bonnet--Myers theorem gives $D\leq\pi/\sqrt{\kappa}$. In the maximal diameter case, Cheng's rigidity theorem \cite{Cheng1975} implies that $(N,g)$ is isometric to the round sphere of sectional curvature $\kappa$, and equality holds in \eqref{eq:intro-BG}. Another equality case is provided by the standard real projective space of sectional curvature $\kappa$, whose diameter is $\pi/(2\sqrt{\kappa})$.

When $\kappa\leq0$, however, the comparison space is noncompact, and a model ball of radius $D$ has diameter $2D$. Thus the comparison in \eqref{eq:intro-BG} does not fully exploit the global constraint that the distance between any two points of $N$ is at most $D$. In particular, when $\operatorname{Ric}_g\geq0$, inequality \eqref{eq:intro-BG} reduces to
\begin{equation*}
    V\leq\omega_nD^n,
\end{equation*}
where $\omega_n$ denotes the volume of the Euclidean unit ball. It is natural to ask to what extent this bound can be improved and how the optimal constant depends on the geometry and topology of the underlying manifold.

The significance of this question is already evident in dimension two. A celebrated conjecture of Alexandrov \cite{Alex} asserts that every closed convex surface of area $A$ and intrinsic diameter $D$ satisfies
\begin{equation*}
    A\leq\frac{\pi}{2}D^2,
\end{equation*}
with equality precisely for the double of a Euclidean disk of radius $D/2$. This represents an improvement by a factor of two over the classical Bishop--Gromov bound. Earlier contributions to this problem include the work of Calabi and Cao \cite{CalabiCao1992}, Shioya \cite{Shioya2015}, Freitas and Krej\v{c}i\v{r}\'ik \cite{FreitasKrejcirik2015}, and Stehl\'ik \cite{Stehlik2026}. A recent preprint of Tseng~\cite{Tseng} presents a proof of the conjecture, including the equality case, using a two-point maximum argument and a trace identity for the Green function on a two-sphere.

In higher dimensions, Grove and Petersen \cite{GrovePetersen1992} established sharp volume estimates for closed Riemannian manifolds under a lower sectional curvature bound and an upper bound on the radius. Under two-sided bounds on the Ricci curvature, Wu \cite{Wu1995} investigated the sharpness of the Bishop--Gromov volume estimate for manifolds of prescribed diameter.

In this paper, we develop a probabilistic approach to the isodiametric problem, motivated by the second variation argument underlying the classical Bishop--Gromov volume comparison theorem.

Recall that along a minimizing geodesic, the second variation of length is nonnegative for variations with fixed endpoints. Away from the cut locus, the index lemma allows one to estimate the Hessian of the distance from a fixed point by evaluating the index form on suitable vector fields. Taking the trace under a lower Ricci curvature bound yields Laplacian comparison. Alternatively, one can derive the same comparison from the Riccati equation for the shape operators of geodesic spheres.

Inspired in part by Tseng's two-point argument, we vary the endpoints of a minimizing geodesic in opposite directions under parallel transport.
 The second variation of length can then have either sign. To recover a sign after averaging, we realize these displacements as the steps of a coupled geodesic random walk. The expected increments of any bounded function of the endpoint pair telescope, so their sum divided by the total diffusive time tends to zero. We apply this observation to the half-distance through smooth upper supports obtained by fixing the midpoint of each marked segment. This gives an averaged second variation inequality to which we can apply Laplacian comparison on both halves of the segment.

We briefly describe the construction, referring to Section~\ref{sec:walk} for details.

Let $\mathcal G$ denote the space of marked minimizing geodesics on $N$, including constant geodesics. For $\gamma\in\mathcal G$ with endpoints $x$ and $y$, let $P_\gamma:T_xN\to T_yN$ denote parallel transport along $\gamma$ and write $r(\gamma)=d(x,y)$ and $t(\gamma)=r(\gamma)/2$.

Starting from an arbitrary pair $(x,y)$, choose a minimizing geodesic $\gamma$ from $x$ to $y$ and an orthonormal frame $(e_1,\ldots,e_n)$ at $x$. If $x\neq y$, take $e_1$ to be the initial unit tangent of $\gamma$. At coincidence any orthonormal frame is allowed. For a fixed step size $h>0$, the endpoints move simultaneously according to
\begin{equation*}
(x,y)\longmapsto\bigl(\exp_x(\pm he_i),\exp_y(\mp hP_\gamma e_i)\bigr),
\end{equation*}
where each of the $2n$ signed directions is chosen with equal probability. At the new pair, a minimizing geodesic and an orthonormal frame are chosen afresh, and the procedure is repeated. We call this process the \emph{oppositely coupled geodesic random walk}, or simply the \emph{opposite walk}.

Let $Z_j\in\mathcal G$ denote the marked minimizing geodesic at the beginning of the $j$-th step. We consider the averaged occupation measures
\[
\Pi_{h,k}=\frac1k\sum_{j=0}^{k-1}\operatorname{Law}(Z_j)
\]
and their weak subsequential limits as $h\to0$ and $kh^2\to\infty$. Such limits exist by compactness of $\mathcal G$ and will be called \emph{limiting occupation measures} of the opposite walk. The initial pair and the admissible choices of minimizing geodesics and orthonormal frames may vary along the sequence. No uniqueness of the limiting occupation measure is assumed.

Our first main result gives a Bishop--Gromov comparison for the distribution of the half-distance and characterizes equality.

\begin{theorem}
\label{thm:intro-comparison}
Let $(N^n,g)$ be a closed connected Riemannian manifold of dimension $n\geq2$ satisfying $\operatorname{Ric}_g\geq(n-1)\kappa g$. Then, for every limiting occupation measure $\Pi$ of the opposite walk, the following statements hold.
\begin{enumerate}
    \item[\textup{(i)}] The function $s\mapsto\Pi\{t<s\}/V_\kappa(s)$ is nonincreasing on $(0,D/2]$.

    \item[\textup{(ii)}] For every $0<s\leq D$, we have
    \begin{equation}\label{eq:intro-distance-comparison}
    \Pi\{r<s\}\geq\frac{V_\kappa(s/2)}{V_\kappa(D/2)}.
    \end{equation}

    \item[\textup{(iii)}] The limit
    \begin{equation}\label{eq:intro-density}
    \Theta_\Pi:=\lim_{\varepsilon\downarrow0}
    \frac{V\Pi\{r<2\varepsilon\}}{\omega_n\varepsilon^n}
    \end{equation}
    exists and is finite and strictly positive. In particular,
    \begin{equation}\label{eq:intro-volume}
    V\leq\Theta_\Pi V_\kappa(D/2).
    \end{equation}

    \item[\textup{(iv)}] Equality in \eqref{eq:intro-volume} is equivalent to equality in \eqref{eq:intro-distance-comparison} for some $0<s<D$. These equalities hold if and only if $\kappa>0$ and $(N,g)$ is the round sphere or the standard real projective space of sectional curvature $\kappa$.
\end{enumerate}
\end{theorem}

We refer to $\Theta_\Pi$ as the \emph{diagonal density} of $\Pi$. It measures the concentration of the joint endpoint distribution near the diagonal of $N\times N$. For comparison, two independent uniformly distributed points have diagonal density $2^n$ under the normalization \eqref{eq:intro-density}.

When $\operatorname{Ric}_g\geq0$, inequality \eqref{eq:intro-volume} becomes
\begin{equation*}
V\leq\frac{\Theta_\Pi}{2^n}\omega_nD^n.
\end{equation*}
Thus any upper bound for $\Theta_\Pi$ strictly below $2^n$ improves the classical Bishop--Gromov estimate.

Our second main result provides an analytic representation of the diagonal density in terms of the Green function of $N$.
Let $G$ be the normalized Green function satisfying $\Delta_xG=\frac1V-\delta_y$ and $\int_NG(x,y)\,d\operatorname{vol}(x)=0$. For each nonconstant marked minimizing geodesic $\gamma$ joining $x$ to $y$, define the parallel transport trace of the mixed Hessian of $G$ by
\begin{equation*}
    \mathcal Q(\gamma):=
    \sum_{i=1}^n\operatorname{Hess}_{N\times N}G
    \bigl((e_i,0),(0,P_\gamma e_i)\bigr),
\end{equation*}
where $\{e_1,\ldots,e_n\}$ is any orthonormal basis of $T_xN$.

\begin{theorem}\label{thm:intro-green}
Let $(N^n,g)$ be a closed connected Riemannian manifold of dimension $n\geq2$. For every limiting occupation measure $\Pi$ of the opposite walk, $\mathcal Q\in L^1(\mathcal G,\Pi)$ and
\begin{equation*}
    \Theta_\Pi=2^{n-1}\left(1-V\int_{\mathcal G}\mathcal Q\,d\Pi\right).
\end{equation*}
\end{theorem}

By Theorems~\ref{thm:intro-comparison} and~\ref{thm:intro-green}, a lower bound for the average of $\mathcal Q$ gives an upper bound for the volume. 

For the two classes of manifolds below, Hodge theory expresses the mixed Hessian trace of the Green function in terms of harmonic one-forms. This leads to the following isodiametric inequalities.

\begin{theorem}
\label{thm:intro-isodiametric}
Let $(N^n,g)$ be a closed connected Riemannian manifold of dimension $n\geq2$.
\begin{enumerate}
\item[\textup{(i)}] If $N$ is an oriented surface of genus $\mathfrak g$ with Gaussian curvature $K\geq\kappa$, then
\begin{equation*}
V\leq 2(1+\mathfrak g)V_\kappa(D/2).
\end{equation*}
Equality holds if and only if $\kappa>0$ and $(N,g)$ is the round sphere of curvature $\kappa$.

\item[\textup{(ii)}] If $(N,g)$ is a nonflat hyperk\"ahler four-manifold, then
\begin{equation*}
V<\frac{\pi^2}{4}D^4.
\end{equation*}
In particular, this holds for every Ricci-flat metric on a K3 surface.
\end{enumerate}
\end{theorem}

\begin{remark}
For a smooth two-sphere with nonnegative Gaussian
curvature, part~(i) recovers Alexandrov's area bound,
with strict inequality in the smooth category.
The comparison also applies to arbitrary lower
bounds on the Gaussian curvature.

In particular, for $\kappa<0$, the upper bound in part~(i) is
strictly smaller than the Bishop--Gromov bound
$V_\kappa(D)$ precisely when
$\cosh(\sqrt{-\kappa}\,D/2)>\mathfrak g$.

On a flat $n$-torus, Hodge theory gives $\Theta_\Pi=2^n$ for every limiting occupation measure, so \eqref{eq:intro-volume} with $\kappa=0$ recovers the classical bound $V\leq\omega_nD^n$. The flat four-torus associated with the dual root lattice $A_4^*$ has $V/D^4=5\sqrt5/4>\pi^2/4$. Thus the nonflatness assumption in Theorem~\ref{thm:intro-isodiametric}\textup{(ii)} is essential. 
\end{remark}

Section~\ref{sec:walk} introduces the opposite walk and establishes the balance identities for its limiting occupation measures. In Section~\ref{sec:comparison}, we prove Theorem~\ref{thm:intro-comparison}, derive a formula for the volume deficit and characterize equality. In Section~\ref{sec:green}, we use heat kernel regularization and synchronous variations to establish the Green function representation of the diagonal density in Theorem~\ref{thm:intro-green}. In Section~\ref{sec:hodge}, we express the mixed Hessian trace of the Green function in terms of harmonic one-forms under a parallel endomorphism hypothesis, classify the manifolds satisfying this hypothesis and prove Theorem~\ref{thm:intro-isodiametric}.

\section{Oppositely coupled geodesic random walk}
\label{sec:walk}

In this section, we construct probability measures on the space of marked minimizing geodesics by coupling two geodesic random walks. The use of geodesic random walks to construct couplings on Riemannian manifolds goes back to von Renesse \cite{vonRenesse2004} and was further developed by Kuwada \cite{Kuwada2012}. One advantage of this discrete approach is that it allows one to handle the cut locus directly through estimates on individual steps.

The coupling considered here reverses all components of the increment after parallel transport along a minimizing geodesic. Our main interest lies in the limiting occupation measures of the coupled walk. We establish a balance identity for smooth functions and a one-sided version applicable to the distance function. These two properties will be used in Sections~\ref{sec:comparison} and~\ref{sec:green} to study the distribution of distances and the diagonal density.

\subsection{The opposite walk and its limiting occupation measures}

Throughout the paper, $(N^n,g)$ is a smooth closed connected Riemannian manifold of dimension $n\geq2$. We write
\[
R=\frac D2,\qquad d\bar v=\frac1V\,d\operatorname{vol}.
\]
We equip $N\times N$ with the product metric and adopt the convention $\Delta=\operatorname{div}\nabla$. Our curvature convention is such that $\langle\operatorname{Rm}(E,T)T,E\rangle$ is the sectional curvature of the plane spanned by an orthonormal pair $E,T$.

We parametrize an oriented minimizing geodesic by its midpoint and half of its velocity vector at the midpoint. More precisely, we define the space of marked minimizing geodesics by
\begin{equation*}
\mathcal G=\left\{(p,z)\in TN:|z|\leq R,\ d(\exp_p(-z),\exp_p z)=2|z|\right\}.
\end{equation*}
We identify $(p,z)\in\mathcal G$ with the constant-speed minimizing geodesic $\gamma(s)=\exp_p((2s-1)z)$, $0\leq s\leq1$. In particular, the zero section corresponds to constant geodesics. We endow $\mathcal G$ with the subspace topology inherited from $TN$. Since $\mathcal G$ is a closed subset of the compact radius-$R$ disk bundle of $TN$, it is a compact metrizable space.

Denote the endpoint and midpoint maps by
\[
\operatorname{ev}_0(\gamma)=x=\exp_p(-z),\qquad
\operatorname{ev}_1(\gamma)=y=\exp_p z,\qquad
\operatorname{ev}_{\mathrm{md}}(\gamma)=p,
\]
and put $\pi=(\operatorname{ev}_0,\operatorname{ev}_1)$. We write
\[
r(\gamma)=d(x,y)=2|z|,\qquad t(\gamma)=\frac{r(\gamma)}2=|z|,
\]
and refer to $t$ as the half-distance. We also regard $r$ and $t$ as functions on $N\times N$ whenever convenient.

For $\gamma\in\mathcal G$, let $P_\gamma:T_xN\to T_yN$ denote parallel transport along $\gamma$ and let $P_\gamma^*:T_y^*N\to T_x^*N$ be its dual. We set $P_\gamma=\operatorname{Id}$ for constant geodesics and frequently abbreviate $P_\gamma$ to $P$. The endpoint maps, the midpoint map and parallel transport depend continuously on $\gamma$, by smooth dependence of the geodesic and parallel transport equations on their initial data.

The marking is particularly useful at the cut locus, where a pair of points may be joined by several minimizing geodesics with different midpoints and parallel transports.

For a nonconstant mark $\gamma$ from $x$ to $y$, write $\tau_x(\gamma)=\dot\gamma(0)/|\dot\gamma(0)|$ and $\tau_y(\gamma)=P_\gamma\tau_x(\gamma)$ for its initial and terminal unit tangents. We say that an orthonormal frame $(e_1,\ldots,e_n)$ at $x$ is \emph{adapted to $\gamma$} if $e_1=\tau_x(\gamma)$. For a constant mark, every orthonormal frame at $x$ is regarded as adapted.

Fix a step size $h>0$ and an initial pair $X_0=(x_0,y_0)\in N\times N$. Given $X_j=(x_j,y_j)$, choose a minimizing geodesic $Z_j=\gamma_j\in\mathcal G$ from $x_j$ to $y_j$ and an orthonormal frame $(e_1,\ldots,e_n)$ at $x_j$ adapted to $\gamma_j$. Conditional on these choices, select $(i,\sigma)$ uniformly from $\{1,\ldots,n\}\times\{-1,1\}$ and set
\begin{equation*}
X_{j+1}=\left(\exp_{x_j}(\sigma he_i),\exp_{y_j}(-\sigma hP_{\gamma_j}e_i)\right).
\end{equation*}
At the new pair, a minimizing geodesic and an adapted frame are chosen. We call this process the \emph{oppositely coupled geodesic random walk}, or simply the \emph{opposite walk}.

The choices of minimizing geodesics and adapted frames may depend on the preceding history of the walk. For a finite walk with a fixed initial pair, these choices can be made successively at the nodes of its finite probability tree. We denote by $\mathcal F_j$ the information available immediately before selecting the random direction and sign at the $j$-th step, including the chosen geodesic and frame.

For a walk of $k$ steps, define its averaged occupation measure on $\mathcal G$ by
\begin{equation*}
\Pi_{h,k}=\frac1k\sum_{j=0}^{k-1}\operatorname{Law}(Z_j).
\end{equation*}
Thus, for every $F\in C(\mathcal G)$,
\[
\int_{\mathcal G}F\,d\Pi_{h,k}=\frac1k\sum_{j=0}^{k-1}\mathbb E[F(Z_j)].
\]

\begin{definition}\label{def:walk-limit}
A probability measure $\Pi$ on $\mathcal G$ is called a \emph{limiting occupation measure} of the opposite walk if it is a weak subsequential limit of $\Pi_{h,k}$ along a sequence satisfying
\begin{equation}\label{eq:limiting-regime}
h\longrightarrow0,\qquad kh^2\longrightarrow\infty.
\end{equation}
\end{definition}

The first condition in \eqref{eq:limiting-regime} gives rise to a second-order differential operator, while the second ensures that the contributions of the initial and terminal states disappear after averaging. We allow the initial pair and the choices of geodesics and adapted frames to vary along the sequence. All the results below hold for every such limiting occupation measure.

\subsection{Balance identities and endpoint distributions}

For $\gamma\in\mathcal G$ with endpoints $x,y$, choose any orthonormal frame $(e_1,\ldots,e_n)$ at $x$ and put $V_i=(e_i,-Pe_i)$. The second-order operator associated with the opposite walk is
\begin{equation}\label{eq:opposite-operator}
\mathcal Lu(\gamma)=\sum_{i=1}^n\operatorname{Hess}_{N\times N}u(V_i,V_i),\qquad u\in C^2(N\times N).
\end{equation}
The one-step law of the walk may depend on the chosen frame. The operator $\mathcal L$ is independent of it, since it is the trace on $T_xN$ of the pullback of the product Hessian by $v\mapsto(v,-Pv)$. In terms of the partial Laplacians and the mixed Hessian, we have
\begin{equation}\label{eq:opposite-mixed}
\mathcal Lu=\Delta_xu+\Delta_yu-2\operatorname{tr}_{P}\nabla^2_{xy}u,
\end{equation}
where
\[
\operatorname{tr}_{P}\nabla^2_{xy}u
=\sum_{i=1}^n\operatorname{Hess}_{N\times N}u((e_i,0),(0,Pe_i)).
\]
In particular, $\mathcal L$ maps $C^2(N\times N)$ into $C(\mathcal G)$.

The operator has a simple interpretation in Euclidean space. In the midpoint coordinates $p=(x+y)/2$ and $z=(y-x)/2$, an opposite displacement leaves $p$ fixed and sends $z$ to $z-v$. Consequently, $\mathcal L=\Delta_z$. In particular, for a radial function $u=\psi(t)$ with $t=|z|>0$,
\begin{equation*}
\mathcal L(\psi\circ t)=\psi''(t)+\frac{n-1}{t}\psi'(t).
\end{equation*}
This observation motivates the use of the half-distance and suggests a comparison with the radial Laplacian on a space form under a lower Ricci curvature bound.

\begin{definition}\label{def:balanced}
A probability measure $\Pi$ on $\mathcal G$ is called \emph{balanced} if
\begin{equation}\label{eq:balance}
\int_{\mathcal G}\mathcal Lu\,d\Pi=0
\qquad\text{for every }u\in C^\infty(N\times N).
\end{equation}
\end{definition}

By approximation, \eqref{eq:balance} also holds for every $u\in C^2(N\times N)$.

\begin{proposition}\label{prop:balanced-limit}
Every sequence of averaged occupation measures satisfying \eqref{eq:limiting-regime} admits a weakly convergent subsequence, and every subsequential limit is balanced. Moreover, every balanced probability measure $\Pi$ has uniform endpoint marginals,
\begin{equation}\label{eq:uniform-marginals}
(\operatorname{ev}_0)_\#\Pi=(\operatorname{ev}_1)_\#\Pi=d\bar v.
\end{equation}
\end{proposition}

\begin{proof}
The existence of a weakly convergent subsequence follows from the compactness of $\mathcal G$.

Fix $u\in C^\infty(N\times N)$. At the $j$-th step, consider the product geodesics $c_i(s)=(\exp_{x_j}(se_i),\exp_{y_j}(-sP_{\gamma_j}e_i))$. Since $\dot c_i(0)=V_i$, Taylor expansion gives
\[
u(c_i(h))+u(c_i(-h))-2u(X_j)
=h^2\operatorname{Hess}_{N\times N}u(V_i,V_i)+O_u(h^4).
\]
The remainder is uniform in the endpoints, the chosen minimizing geodesic and the orthonormal basis, by compactness. Averaging over the $2n$ possible increments yields
\begin{equation}\label{eq:conditional-expansion}
\mathbb E[u(X_{j+1})-u(X_j)\mid\mathcal F_j]
=\frac{h^2}{2n}\mathcal Lu(Z_j)+O_u(h^4).
\end{equation}
Taking expectations and summing over $j=0,\ldots,k-1$, we obtain
\[
\mathbb E[u(X_k)-u(X_0)]
=\frac{kh^2}{2n}\int_{\mathcal G}\mathcal Lu\,d\Pi_{h,k}+O_u(kh^4).
\]
Consequently,
\begin{equation*}
\left|\int_{\mathcal G}\mathcal Lu\,d\Pi_{h,k}\right|
\leq\frac{4n\|u\|_\infty}{kh^2}+C_uh^2.
\end{equation*}
The right-hand side tends to zero under \eqref{eq:limiting-regime}. Since $\mathcal Lu$ is continuous on $\mathcal G$, passage to the weak limit proves \eqref{eq:balance}.

Let $\nu$ be either endpoint marginal of a balanced probability measure. Applying \eqref{eq:balance} to functions of the form $u(x,y)=f(x)$ or $u(x,y)=f(y)$ gives $\int_N\Delta f\,d\nu=0$ for every $f\in C^\infty(N)$. For any $\varphi\in C^\infty(N)$, the Poisson equation
\[
\Delta f=\varphi-\int_N\varphi\,d\bar v
\]
admits a smooth solution since $N$ is closed and connected. It follows that $\int_N\varphi\,d\nu=\int_N\varphi\,d\bar v$, proving \eqref{eq:uniform-marginals}.
\end{proof}

For a smooth function $F$ on $N\times N$ and a smooth function $\psi$ of one variable, the chain rule gives
\begin{equation}\label{eq:operator-chain-rule}
\mathcal L(\psi\circ F)=\psi''(F)\sum_{i=1}^n(dF(V_i))^2+\psi'(F)\mathcal LF.
\end{equation}
Together with \eqref{eq:balance}, this identity allows us to study the distribution of $F$ through its first and second derivatives along the opposite directions.

Our principal observable is the half-distance $t=d(x,y)/2$, which fails to be smooth along the diagonal and at the cut locus. The following one-sided version of the balance identity allows us to work directly with continuous functions admitting suitable upper supports.

\begin{lemma}\label{lem:one-sided-balance}
Let $F\in C(N\times N)$ and $B\in C(\mathcal G)$. Suppose that
\begin{equation}\label{eq:one-sided-increment}
\mathbb E[F(X_{j+1})-F(X_j)\mid\mathcal F_j]
\leq\frac{h^2}{2n}B(Z_j)+o(h^2)
\end{equation}
uniformly over all steps, histories and admissible choices of geodesics and orthonormal bases. Then every limiting occupation measure $\Pi$ of the opposite walk satisfies
\begin{equation*}
\int_{\mathcal G}B\,d\Pi\geq0.
\end{equation*}
\end{lemma}

\begin{proof}
Taking expectations in \eqref{eq:one-sided-increment} and summing over the steps yields
\[
\int_{\mathcal G}B\,d\Pi_{h,k}
\geq\frac{2n}{kh^2}\mathbb E[F(X_k)-F(X_0)]-o(1).
\]
The conclusion follows from the boundedness of $F$, the continuity of $B$ and passage to the weak limit under \eqref{eq:limiting-regime}.
\end{proof}

A sufficient condition for \eqref{eq:one-sided-increment} is the existence of a uniform family of upper supports. Suppose that for some $\delta>0$ and every $\gamma\in\mathcal G$ there is a $C^2$ function $F_\gamma$ on the ball $B(\pi(\gamma),\delta)$ in the product metric such that $F\leq F_\gamma$ throughout this ball and
\[
F(\pi(\gamma))=F_\gamma(\pi(\gamma)),\qquad
\mathcal LF_\gamma(\gamma)\leq B(\gamma).
\]
Assume that $F_\gamma(q)$ and its first two derivatives in $q$ depend continuously on $(\gamma,q)$ for $d_{N\times N}(q,\pi(\gamma))<\delta$. Each step follows a product geodesic of length $\sqrt2\,h$. For $\sqrt2\,h<\delta/2$ the relevant pairs $(\gamma,q)$ lie in the compact set $d_{N\times N}(q,\pi(\gamma))\leq\delta/2$. The Taylor expansion in \eqref{eq:conditional-expansion} therefore has a uniform remainder when applied to $F_{\gamma_j}$, and the upper support property gives \eqref{eq:one-sided-increment}.

For the half-distance, the midpoint of a marked geodesic provides a natural upper support. Given a nonconstant $\gamma\in\mathcal G$ with midpoint $p$ and endpoints $x,y$, put
\begin{equation}\label{eq:midpoint-support}
c_p(x',y')=\frac12\bigl(d(p,x')+d(p,y')\bigr).
\end{equation}
The triangle inequality gives $t(x',y')\leq c_p(x',y')$, with equality at $(x,y)$. Moreover, $c_p$ is smooth near $(x,y)$, even when $x$ and $y$ form a cut pair. Indeed, $p$ lies in the interior of a minimizing geodesic from $x$ to $y$, so $p$ belongs to neither $\operatorname{Cut}(x)$ nor $\operatorname{Cut}(y)$. By symmetry of the cut relation, neither endpoint belongs to $\operatorname{Cut}(p)$. For every $\delta>0$, the resulting family of upper supports is uniformly smooth in a neighborhood of the graph of $\pi$ over $\{t\geq\delta\}$, by compactness.

Write $r_p=d(p,\cdot)$. For any orthonormal frame at $x$, the first variation formula gives $dc_p(V_i)=-\langle e_i,\tau_x(\gamma)\rangle$. In a frame adapted to $\gamma$ we therefore have
\begin{equation}\label{eq:midpoint-derivatives}
dc_p(V_i)=-\delta_{1i},\qquad
\mathcal Lc_p(\gamma)=\frac12\bigl(\Delta r_p(x)+\Delta r_p(y)\bigr).
\end{equation}
We shall denote the last quantity by $\Lambda(\gamma)$. It is continuous on $\mathcal G\setminus\{t=0\}$.

\begin{proposition}\label{prop:radial-balance}
Let $\Pi$ be a limiting occupation measure of the opposite walk. For every nondecreasing $\psi\in C^2([0,\infty))$ which is constant near zero, we have
\begin{equation}\label{eq:radial-balance}
\int_{\mathcal G}\bigl(\psi''(t)+\Lambda(\gamma)\psi'(t)\bigr)\,d\Pi(\gamma)\geq0,
\end{equation}
where the integrand is understood to vanish on constant geodesics.
\end{proposition}

\begin{proof}
Since $\psi$ is nondecreasing, $\psi\circ c_p$ is an upper support for $\psi\circ t$ at the endpoints of every nonconstant marked geodesic. By \eqref{eq:operator-chain-rule} and \eqref{eq:midpoint-derivatives},
\[
\mathcal L(\psi\circ c_p)(\gamma)=\psi''(t)+\Lambda(\gamma)\psi'(t).
\]
Choose $\delta>0$ so that $\psi$ is constant on $[0,2\delta]$. A single step changes $t$ by at most $h$ by the triangle inequality. Thus for $t<\delta$ and $h<\delta$ the increment of $\psi\circ t$ vanishes. For $t\geq\delta$ the uniform smoothness of the midpoint supports gives a uniform second-order Taylor expansion of $\psi\circ c_p$. Lemma~\ref{lem:one-sided-balance} now proves \eqref{eq:radial-balance}.
\end{proof}

The radial balance inequality is the starting point of our volume comparison theorem. It expresses the nonnegativity of the averaged second variation of the upper supports under opposite endpoint displacements. No curvature assumption has been used so far.

We conclude this section with a regularity property of the half-distance distribution.

\begin{proposition}\label{prop:no-distance-atoms}
For every limiting occupation measure $\Pi$ of the opposite walk, the measure $\mu=t_\#\Pi$ has no atoms. In particular,
\begin{equation*}
\Pi\{t=0\}=\Pi\{t=R\}=0.
\end{equation*}
\end{proposition}

\begin{proof}
We first exclude an atom at zero. Put $\rho=t^2/2=d(x,y)^2/8$, which is smooth in a neighborhood of the diagonal. Choose $\chi\in C_c^\infty(\mathbb R)$ satisfying $\chi(s)=s$ near zero and set
\[
u_\varepsilon(x,y)=\varepsilon^2\chi\left(\frac{\rho(x,y)}{\varepsilon^2}\right).
\]
For sufficiently small $\varepsilon$, this defines a smooth function on $N\times N$. At a diagonal point $(x,x)$, the product geodesic $s\mapsto(\exp_x(se_i),\exp_x(-se_i))$ satisfies $\rho=s^2/2$ for small $s$. Hence $\mathcal Lu_\varepsilon=n$ on $\{t=0\}$.

On the support of the derivatives of $u_\varepsilon$, we have $t=O(\varepsilon)$, $|d\rho|=O(\varepsilon)$ and $|\operatorname{Hess}\rho|=O(1)$. The chain rule therefore gives a uniform bound for $|\mathcal Lu_\varepsilon|$. Moreover, $\mathcal Lu_\varepsilon$ vanishes eventually at every nonconstant marked geodesic. Applying \eqref{eq:balance} and passing to the limit by dominated convergence yields
\[
0=\lim_{\varepsilon\downarrow0}\int_{\mathcal G}\mathcal Lu_\varepsilon\,d\Pi=n\mu(\{0\}).
\]

Now fix $a\in(0,R]$. Choose a nonnegative function $\eta\in C_c^\infty((-1,1))$ with $\eta'(0)=-1$, and define $\psi_\varepsilon$ by
\[
\psi_\varepsilon'(s)=\varepsilon\eta\left(\frac{s-a}{\varepsilon}\right).
\]
For $\varepsilon<a/2$, this is an admissible test function in Proposition~\ref{prop:radial-balance}. Thus
\[
0\leq\int_{\mathcal G}\left[
\eta'\left(\frac{t-a}{\varepsilon}\right)
+\varepsilon\Lambda(\gamma)\eta\left(\frac{t-a}{\varepsilon}\right)
\right]d\Pi.
\]
Since $\Lambda$ is bounded on $\{t\geq a/2\}$, the second term tends uniformly to zero. The first term is uniformly bounded and converges pointwise to $-\mathbf 1_{\{t=a\}}$. Dominated convergence gives $0\leq-\mu(\{a\})$, proving the assertion.
\end{proof}

\section{A two-point volume comparison theorem}
\label{sec:comparison}

We prove Theorem~\ref{thm:intro-comparison} in two stages. We first establish the comparison in parts \textup{(i)}--\textup{(iii)}. We then use the volume deficit to prove the rigidity statement in part \textup{(iv)}. In the classical Bishop--Gromov theorem, Laplacian comparison controls the radial Jacobian about a fixed point. Here the center is the midpoint of a marked minimizing geodesic and varies with the geodesic. Proposition~\ref{prop:radial-balance} allows us to average the two Laplacian comparisons based at this midpoint. The role of the normalized radial Jacobian is then played by the density of the half-distance distribution relative to the model radial measure.

Throughout this section, assume that $\operatorname{Ric}\geq(n-1)\kappa g$. Fix any limiting occupation measure $\Pi$ of the opposite walk and write $\mu=t_\#\Pi$, which is a measure on $[0,R]$ and has no atoms by Proposition~\ref{prop:no-distance-atoms}.

\subsection{Radial comparison and monotonicity}

Let $\operatorname{sn}_\kappa$ solve $f''+\kappa f=0$ with $f(0)=0$ and $f'(0)=1$. Write $c_\kappa=\operatorname{sn}_\kappa'/\operatorname{sn}_\kappa$ and put
\begin{equation*}
w(s)=\operatorname{sn}_\kappa(s)^{n-1},\qquad W(s)=\int_0^s w(u)\,du,\qquad V_\kappa(s)=n\omega_n W(s).
\end{equation*}
When $\kappa>0$, Bonnet--Myers gives $R\leq\pi/(2\sqrt\kappa)$. Thus $w>0$ and $w'/w=(n-1)c_\kappa$ on $(0,R]$.

For a nonconstant mark $\gamma=(p,z)$, let $v=z/t$ and set $\gamma_\pm(s)=\exp_p(\pm sv)$, $0\leq s\leq t$. Write $T_\pm=\dot\gamma_\pm$. Both half-segments point away from $p$, so $T_-(t)=-\tau_x(\gamma)$ and $T_+(t)=\tau_y(\gamma)$. Let $S_\pm(s)$ be the restriction of $\nabla^2 r_p$ to $T_\pm(s)^\perp$, viewed as a self-adjoint endomorphism, where $r_p=d(p,\cdot)$. As observed in Section~\ref{sec:walk}, both half-segments are regular for $0<s\leq t$, even if the original endpoints form a cut pair. In particular, with $h_\pm=\operatorname{tr}S_\pm$ we have $\Lambda(\gamma)=(h_+(t)+h_-(t))/2$.

We retain the error terms in Laplacian comparison. Define
\begin{equation*}
\begin{split}
\mathcal D_\kappa(\gamma)&=\frac{w'(t)}{w(t)}-\Lambda(\gamma),\\
E_\pm(s)&=\operatorname{Ric}(T_\pm,T_\pm)-(n-1)\kappa
             +|S_\pm(s)-c_\kappa(s)I|^2,
\end{split}
\end{equation*}
where the norm is the Hilbert--Schmidt norm. Then
\begin{equation}\label{eq:midpoint-riccati-defect}
\mathcal D_\kappa(\gamma)=\frac12\sum_\pm\int_0^t
\left(\frac{\operatorname{sn}_\kappa(s)}{\operatorname{sn}_\kappa(t)}\right)^2 E_\pm(s)\,ds\geq0.
\end{equation}
Indeed, the Bochner formula for $r_p$ gives $h_\pm'=-|S_\pm|^2-\operatorname{Ric}(T_\pm,T_\pm)$. Using $c_\kappa'+c_\kappa^2=-\kappa$ and completing the square yields
\[
\frac{d}{ds}\left[\operatorname{sn}_\kappa(s)^2
\bigl((n-1)c_\kappa(s)-h_\pm(s)\bigr)\right]
=\operatorname{sn}_\kappa(s)^2 E_\pm(s).
\]
The initial term vanishes since $S_\pm(s)=s^{-1}I+O(s)$ by the Jacobi equation. Integration and averaging give \eqref{eq:midpoint-riccati-defect}. The expansion is uniform by compactness, so $\mathcal D_\kappa=O(t)$ near zero and extends continuously to $\mathcal G$ by zero.

Substitution into the radial balance inequality \eqref{eq:radial-balance} gives
\begin{equation}\label{eq:radial-comparison}
\int_0^R\left(\psi''+\frac{w'}w\psi'\right)d\mu
\geq\int_{\mathcal G}\psi'(t)\mathcal D_\kappa\,d\Pi
\end{equation}
for every nondecreasing $\psi\in C^2([0,\infty))$ constant near zero.

\begin{proposition}\label{prop:radial-density}
There is a nonincreasing right-continuous function $m:(0,R)\to[0,\infty)$ such that
\begin{equation}\label{eq:radial-density}
d\mu(s)=w(s)m(s)\,ds,\qquad
-\mathrm Dm\geq\frac1w\,t_\#(\mathcal D_\kappa\Pi)
\quad\text{on }(0,R),
\end{equation}
where $\mathrm Dm$ is the distributional derivative. Moreover, for some $m_0\in(0,\infty)$,
\begin{equation}\label{eq:radial-asymptotic}
m(s)=m_0(1+O(s^2))\qquad\text{as }s\downarrow0.
\end{equation}
\end{proposition}

\begin{proof}
Given $0\leq\phi\in C_c^\infty(0,R)$, take $\psi'=\phi/w$, extended by zero outside $(0,R)$. Since $\psi''+(w'/w)\psi'=\phi'/w$, \eqref{eq:radial-comparison} gives
\begin{equation*}
\int_{(0,R)}\frac{\phi'}w\,d\mu
\geq\int_{\mathcal G}\frac{\phi(t)}{w(t)}\mathcal D_\kappa\,d\Pi\geq0.
\end{equation*}
Thus the negative distributional derivative of $\nu=w^{-1}\mu$ on $(0,R)$ is a positive Radon measure $\lambda$. On each interval $(a,b)\Subset(0,R)$ the function $s\mapsto-\lambda((a,s])$ has the same distributional derivative as $\nu$. Their difference is a constant distribution, so $\nu$ has a nonincreasing density. The right-continuous representatives agree on overlaps, giving a nonnegative function $m$ on $(0,R)$. This proves \eqref{eq:radial-density}.

To control $m$ near zero we use the exact balance identity. Choose $t_0\in(0,R)$ with $2t_0<\operatorname{inj}(N)$. For $0<t<t_0$, the first variation formula in an adapted frame gives $dt(V_i)=-\delta_{1i}$. We claim that
\begin{equation}\label{eq:local-radial-operator}
\mathcal Lt=\frac{n-1}{t}+O(t).
\end{equation}
Indeed, $\rho=t^2/2$ and the parallel transport along the unique short segment are smooth across the diagonal. The function $\mathcal L\rho$ is symmetric in the endpoints, since interchanging them replaces $P$ by $P^{-1}$ and preserves the trace in \eqref{eq:opposite-operator}. Thus $\mathcal L\rho$ is smooth and even in $z$ in midpoint coordinates. Its value at $z=0$ is $n$, as in the proof of Proposition~\ref{prop:no-distance-atoms}. Hence $1+t\mathcal Lt=\mathcal L\rho=n+O(t^2)$ uniformly, proving the claim.

Let $A=\mathcal Lt-w'(t)/w(t)$ for $0<t<t_0$ and choose a version $a(s)=\mathbb E_\Pi[A\mid t=s]$ with $|a(s)|\leq Cs$, using \eqref{eq:local-radial-operator}. For arbitrary $\phi\in C_c^\infty(0,t_0)$, take $\psi'=\phi/w$ as above. Now $\psi\circ t$ is smooth on $N\times N$, since it is constant near the diagonal and outside the short-distance region. By \eqref{eq:balance} and \eqref{eq:operator-chain-rule},
\[
0=\int_{\mathcal G}\mathcal L(\psi\circ t)\,d\Pi
=\int_0^{t_0}\bigl(\phi'(s)+a(s)\phi(s)\bigr)m(s)\,ds.
\]
It follows that $m$ is locally absolutely continuous and $m'=am$ almost everywhere on $(0,t_0)$. Since $a(s)=O(s)$, we obtain $m(s)=m_0\exp(\int_0^s a(u)\,du)$ for some finite $m_0\geq0$. If $m_0=0$, monotonicity would force $m$ to vanish on $(0,R)$, contradicting $\mu((0,R))=1$. This proves \eqref{eq:radial-asymptotic}.
\end{proof}

\begin{proof}[Proof of Theorem~\ref{thm:intro-comparison}\textup{(i)}--\textup{(iii)}]
For $0<s\leq R$,
\begin{equation}\label{eq:weighted-radial-average}
\frac{\Pi\{t<s\}}{V_\kappa(s)}
=\frac1{n\omega_n}\frac{\int_0^s w(u)m(u)\,du}{W(s)}.
\end{equation}
This weighted average is nonincreasing in $s$. Its value at $R$ is $1/V_\kappa(R)$, since $\mu(\{R\})=0$. Consequently,
\begin{equation}\label{eq:two-point-volume-comparison}
\Pi\{r<u\}\geq\frac{V_\kappa(u/2)}{V_\kappa(R)},\qquad 0<u\leq D.
\end{equation}
At the other endpoint, \eqref{eq:radial-asymptotic} gives
\begin{equation}\label{eq:diagonal-density-m0}
\Pi\{r<2s\}=\frac{m_0}{n}s^n+O(s^{n+2}),\qquad
\Theta_\Pi=\frac{Vm_0}{n\omega_n}\in(0,\infty).
\end{equation}
Thus the limit in \eqref{eq:weighted-radial-average} at zero is $\Theta_\Pi/V$. Comparing it with the value at $R$ yields
\begin{equation}\label{eq:volume-diameter-density}
V\leq\Theta_\Pi V_\kappa(D/2).
\end{equation}
\end{proof}

\subsection{Volume deficit and rigidity}

We now turn to the equality case in Theorem~\ref{thm:intro-comparison}.
Our starting point is an exact formula for the volume deficit, which separates two contributions arising in the comparison argument. The first comes from Laplacian comparison along the two half-segments of a marked minimizing geodesic. The second arises from replacing the half-distance by its smooth midpoint upper support.

The vanishing of the first contribution yields radial curvature rigidity along the marked geodesics in the support of $\Pi$. A priori, however, these geodesics need not cover all directions at their midpoints. To overcome this difficulty, we introduce a lifted balance identity that captures the second contribution and, together with the original balance identity, allows us to propagate the support in all radial directions. This leads first to local rigidity and subsequently to the global classification of the equality cases.

Put $M=N\times N$ and $\Omega=\{q\in M:0<t(q)<R\}$. For $\pi(\gamma)=q\in\Omega$, define
\[
U_\gamma(v)=\bigl((v,-P_\gamma v),-\langle v,\tau_x(\gamma)\rangle\bigr),
\qquad v\in T_xN.
\]
For an orthonormal frame $(e_i)$ at $x$, put $U_i=U_\gamma(e_i)$. In an adapted frame, $U_i=(V_i,-\delta_{1i})$. For $H\in C^\infty(M\times\mathbb R)$ with $H_u\in C_c^\infty(M\times(0,R))$, define
\begin{equation}\label{eq:lifted-operator}
\widehat{\mathcal L}H(\gamma)
=\sum_{i=1}^n\operatorname{Hess}_{M\times\mathbb R}H(U_i,U_i)
+\Lambda(\gamma)H_u,
\end{equation}
where all derivatives of $H$ are evaluated at $(q,t(q))$. This definition is independent of the frame. Near $t=0$ and $t=R$, the operator reduces to $\mathcal L$ acting on the endpoint variables and hence extends continuously to $\mathcal G$.

The geometric meaning of \eqref{eq:lifted-operator} follows directly from \eqref{eq:midpoint-derivatives}. Indeed, since $U_i=(V_i,dc_p(V_i))$ and $\mathcal Lc_p=\Lambda(\gamma)$, the chain rule gives
\[
\widehat{\mathcal L}H(\gamma)
=\mathcal L\bigl(H(\cdot,c_p(\cdot))\bigr)(\gamma),
\]
where $p$ is the midpoint of $\gamma$.

\begin{lemma}\label{lem:lifted-balance}
There exists a nonnegative Radon measure $\sigma$ on $\Omega$ such that
\begin{equation}\label{eq:lifted-balance-measure}
\int_{\mathcal G}\widehat{\mathcal L}H\,d\Pi
=\int_\Omega H_u(q,t(q))\,d\sigma(q)
\end{equation}
for every $H$ as above. On the open set of regular pairs in $\Omega$, namely those joined by a unique nonconjugate minimizing segment, we have
\[
d\sigma=(\Lambda-\mathcal Lt)\,d(\pi_\#\Pi).
\]
\end{lemma}

\begin{proof}
For $\varphi\in C_c^\infty(M\times(0,R))$, extended by zero, put $H_\varphi(q,u)=\int_0^u\varphi(q,s)\,ds$. If $\varphi\geq0$, then $H_\varphi(\cdot,c_p(\cdot))$ is a smooth upper support for $H_\varphi(\cdot,t(\cdot))$ at every nonconstant mark with midpoint $p$. Near the diagonal both functions vanish. The uniform regularity of the midpoint supports established in Section~\ref{sec:walk} and Lemma~\ref{lem:one-sided-balance} therefore give
\[
\int_{\mathcal G}\widehat{\mathcal L}H_\varphi\,d\Pi\geq0.
\]

This positive linear functional of $\varphi$ defines a Radon measure on $M\times(0,R)$. It is supported on the graph of $t$. Indeed, if $\varphi$ is supported away from the graph, then $H_\varphi$ is locally independent of $u$ near every graph point. Consequently, $q\mapsto H_\varphi(q,t(q))$ is smooth, and the functional vanishes by \eqref{eq:balance}. Projecting the measure onto $\Omega$ gives $\sigma$. Since any two primitives of $\varphi$ differ by a smooth function of $q$ alone, another application of \eqref{eq:balance} proves \eqref{eq:lifted-balance-measure}.

Finally, if $\varphi$ is supported over regular pairs, then $H_\varphi(\cdot,t(\cdot))$ is smooth. Since $dt(V_i)=dc_p(V_i)$ at every regular pair, the chain rule gives
\[
\widehat{\mathcal L}H_\varphi
-\mathcal L\bigl(H_\varphi(\cdot,t(\cdot))\bigr)
=(\Lambda-\mathcal Lt)\varphi(q,t(q)).
\]
Integration against $\Pi$ proves the last assertion.
\end{proof}

The lifted balance identity gives an exact expression for the deviation of the half-distance distribution from the model distribution.

\begin{proposition}\label{prop:volume-deficit}
Define
\begin{equation}\label{eq:normalized-volume-deficit}
\mathcal E_\kappa(\Pi)=\frac{\Theta_\Pi V_\kappa(R)}{V}-1,
\qquad K_R(s)=\frac{W(R)-W(s)}{w(s)},\quad 0<s<R.
\end{equation}
Then
\begin{equation}\label{eq:volume-deficit-identity}
\mathcal E_\kappa(\Pi)
=\int_{\{0<t<R\}}K_R(t)\mathcal D_\kappa\,d\Pi
+\int_\Omega K_R(t(q))\,d\sigma(q).
\end{equation}
In particular,
\begin{equation}\label{eq:ricci-volume-deficit}
\mathcal E_\kappa(\Pi)\geq
\frac12\int_{\{0<t<R\}}K_R(t)\sum_\pm\int_0^t
\left(\frac{\operatorname{sn}_\kappa(s)}{\operatorname{sn}_\kappa(t)}\right)^2
E_\pm(s)\,ds\,d\Pi.
\end{equation}
Equality in \eqref{eq:volume-diameter-density} holds if and only if
\begin{equation}\label{eq:equality-radial-law}
d\mu(s)=\frac{w(s)}{W(R)}\,ds,\qquad 0<s<R.
\end{equation}
\end{proposition}

\begin{proof}
For arbitrary $\phi\in C_c^\infty(0,R)$, take $H(q,u)=\psi(u)$ with $\psi'=\phi/w$ in \eqref{eq:lifted-balance-measure}. Since $\Lambda=w'/w-\mathcal D_\kappa$ and $d\mu=wm\,ds$, we obtain
\[
\int_0^R\phi'(s)m(s)\,ds
=\int_{\{0<t<R\}}\frac{\phi(t)}{w(t)}\mathcal D_\kappa\,d\Pi
+\int_\Omega\frac{\phi(t)}{w(t)}\,d\sigma.
\]
Equivalently, as measures on $(0,R)$,
\begin{equation}\label{eq:radial-measure-inequality}
-\mathrm Dm=\frac1w\left(t_\#(\mathcal D_\kappa\Pi)+t_\#\sigma\right).
\end{equation}

By \eqref{eq:diagonal-density-m0}, $\mathcal E_\kappa(\Pi)=m_0W(R)-1$. Taking the right-continuous representative of $m$, we have $m_0-m(s)=(-\mathrm Dm)((0,s])$. Tonelli's theorem therefore gives
\begin{equation*}
\mathcal E_\kappa(\Pi)
=\int_0^R w(s)(m_0-m(s))\,ds
=\int_{(0,R)}(W(R)-W(s))\,d(-\mathrm Dm)(s).
\end{equation*}
Substituting \eqref{eq:radial-measure-inequality} proves \eqref{eq:volume-deficit-identity}, and \eqref{eq:midpoint-riccati-defect} gives \eqref{eq:ricci-volume-deficit}. All integrands are nonnegative, so the substitution is justified by monotone convergence near the endpoints. Since $W(R)-W(s)>0$ for $s<R$, the deficit vanishes precisely when $m$ is constant. Normalization then gives \eqref{eq:equality-radial-law}.
\end{proof}

The two terms in \eqref{eq:volume-deficit-identity} have distinct geometric meanings. The first measures the loss in Laplacian comparison along the two half-segments. The second measures the loss in passing from the half-distance to its midpoint upper support and may be nonzero even at regular pairs.

In the Ricci-flat case with $\kappa=0$, \eqref{eq:ricci-volume-deficit} reduces to
\begin{equation*}
\mathcal E_0(\Pi)\geq\frac1{2n}\int_{\{0<t<R\}}
\frac{R^n-t^n}{t^{n+1}}\sum_\pm\int_0^t
|sS_\pm(s)-I|^2\,ds\,d\Pi.
\end{equation*}
Thus the volume deficit controls the deviation of the shape operators of the distance spheres centered at the marked midpoints from their Euclidean values.

We now analyze equality in the monotonicity formula. Let
$S=\pi(\operatorname{supp}\Pi)=\operatorname{supp}(\pi_\#\Pi)$,
where the second equality follows from compactness. Suppose that for some $0<a<b\leq R$,
\begin{equation}\label{eq:interval-equality}
\frac{\Pi\{t<a\}}{V_\kappa(a)}
=\frac{\Pi\{t<b\}}{V_\kappa(b)}.
\end{equation}
By \eqref{eq:weighted-radial-average}, the $w$-weighted averages of $m$ on $(0,a)$ and $(a,b)$ agree. Since $m$ is nonincreasing, it is constant on $(0,b)$. It follows from \eqref{eq:radial-measure-inequality} that both $\mathcal D_\kappa\Pi$ and $\sigma$ vanish on $0<t<b$. In particular, the lifted balance identity becomes
\begin{equation}\label{eq:lifted-opposite-balance}
\int_{\mathcal G}\widehat{\mathcal L}H\,d\Pi=0,
\qquad H\in C_c^\infty(M\times(0,b)).
\end{equation}

\begin{proposition}\label{prop:radial-curvature-rigidity}
Under \eqref{eq:interval-equality}, every $\gamma\in\operatorname{supp}\Pi$ with $0<t<b$ satisfies
\begin{equation}\label{eq:radial-curvature-rigidity}
\operatorname{Rm}(X,T)T=\kappa X,\qquad X\perp T,
\end{equation}
along the entire segment, where $T$ is its unit tangent vector. In particular, its endpoints are nonconjugate.
\end{proposition}

\begin{proof}
By continuity, $\mathcal D_\kappa$ vanishes at every such mark. The nonnegative integrands in \eqref{eq:midpoint-riccati-defect} then give $S_\pm(s)=c_\kappa(s)I$ for $0<s\leq t$. The matrix Riccati equation
\[
\nabla_{T_\pm}S_\pm+S_\pm^2+\operatorname{Rm}(\cdot,T_\pm)T_\pm=0
\]
and the identity $c_\kappa'+c_\kappa^2=-\kappa$ imply \eqref{eq:radial-curvature-rigidity}, including the midpoint by continuity. The normal Jacobi equation along the full segment is therefore the model equation. Since $2t<D$ and, for $\kappa>0$, $D\leq\pi/\sqrt\kappa$, we have $\operatorname{sn}_\kappa(2t)>0$. Thus the endpoints are nonconjugate.
\end{proof}

The preceding proposition determines the radial curvature along the marked geodesics in $\operatorname{supp}\Pi$. To recover the geometry in every direction at their midpoints, we use the lifted balance identity to exclude multiple minimizers and the original balance identity to propagate the support.

\begin{lemma}\label{lem:two-point-model-ball}
Under \eqref{eq:interval-equality}, every pair $q=(x,y)\in S$ with $0<t(q)<b$ is joined by a unique minimizing geodesic. If $p$ is its midpoint, then the open ball $B(p,b)$, with its Riemannian metric, is isometric to the model ball of curvature $\kappa$ and radius $b$. Moreover, for every unit vector $v\in T_pN$ and $0\leq s\leq b$,
\begin{equation}\label{eq:opposite-model-rays}
q_v(s):=(\exp_p(-sv),\exp_p(sv))\in S,\qquad t(q_v(s))=s.
\end{equation}
\end{lemma}

\begin{proof}
We first establish a contact property common to the balance identities \eqref{eq:balance} and \eqref{eq:lifted-opposite-balance}. Write $A$ for the corresponding operator, $\rho$ for the projection and $W_i$ for its second-order directions. Thus $(A,\rho,W_i)$ is either $(\mathcal L,\pi,V_i)$ or $(\widehat{\mathcal L},(\pi,t),U_i)$. In the latter case we work in $M\times(0,b)$.

We claim that if a smooth function $f$ has a local maximum at $\xi$ on $\rho(\operatorname{supp}\Pi)$, then for some $\gamma\in\operatorname{supp}\Pi$ with $\rho(\gamma)=\xi$,
\begin{equation}\label{eq:opposite-support-contact}
Q_f(\gamma):=\sum_{i=1}^n(df_\xi(W_i))^2=0.
\end{equation}
Indeed, normalize $f(\xi)=0$ and subtract a squared coordinate distance to $\xi$ to make the maximum strict without changing its differential there. If the claim fails, compactness and continuity give $Q_f\geq c>0$ and $|Af|\leq C$ on all support marks over a sufficiently small neighborhood of $\xi$.

Choose a smooth cutoff $\chi$ supported in this neighborhood and equal to one near $\xi$. By strictness of the maximum, for sufficiently small $\delta>0$ the function $(f+\delta)_+^3$ vanishes near the projected support wherever $\chi$ varies. Testing the corresponding balance identity with $\chi(f+\delta)_+^3$ is justified by $C^2$ approximation. On the support where $\chi=1$ and $u=f+\delta>0$, we have $u\leq\delta$ and hence
\[
A(u^3)=6uQ_f+3u^2Af\geq3u(2c-C\delta)>0
\]
provided $C\delta<2c$. The integrand vanishes elsewhere on the support and is strictly positive above a neighborhood of $\xi$, contradicting balance. This proves \eqref{eq:opposite-support-contact}.

Suppose that two distinct minimizing geodesics $\gamma_1,\gamma_2$ join the endpoints of $q\in S$ with $0<t(q)<b$. Let $c_1,c_2$ be their smooth midpoint upper supports from \eqref{eq:midpoint-support}. The function
\[
f(q',u)=u-\tfrac12(c_1(q')+c_2(q'))
\]
has a local maximum at $(q,t(q))$ on the graph of $t$. For any $\gamma\in\operatorname{supp}\Pi$ over $q$, choose a frame adapted to $\gamma$. The first variation formula gives
\[
dc_j(V_1)=-\tfrac12\bigl(
\langle\tau_x(\gamma_j),\tau_x(\gamma)\rangle+
\langle\tau_y(\gamma_j),\tau_y(\gamma)\rangle\bigr)\geq-1.
\]
Equality forces $\gamma=\gamma_j$ by uniqueness of the geodesic with prescribed initial data. Since $\gamma_1\neq\gamma_2$, at least one of these inequalities is strict for every such $\gamma$. Consequently,
\[
df(U_1)=-1-\tfrac12\bigl(dc_1(V_1)+dc_2(V_1)\bigr)<0,
\]
contradicting \eqref{eq:opposite-support-contact} for the lifted balance identity. This argument applies to any two minimizing geodesics, regardless of whether they belong to $\operatorname{supp}\Pi$. The unique minimizer over $q$ belongs to $\operatorname{supp}\Pi$ and is nonconjugate by Proposition~\ref{prop:radial-curvature-rigidity}.

On the open set of regular pairs together with the diagonal, parallel transport $P=P(x,y)$ along the unique minimizing geodesic depends smoothly on $(x,y)$. We claim that $S$ is locally invariant under every smooth time-dependent vector field of the form
$X(\tau,q)=(v(\tau,q),-P(q)v(\tau,q))$.

Work in local Euclidean coordinates near a point of $S$, restricting to a smaller neighborhood so that nearest points in $S$ lie in the interior of the chart. If $q\in S$ is nearest to $z$, apply \eqref{eq:opposite-support-contact} for $\mathcal L$ to $-|\cdot-z|^2$ at $q$. Uniqueness of the mark gives $(z-q)\cdot X(\tau,q)=0$. Along a solution $z'=X(\tau,z)$, the upper right derivative therefore satisfies
\[
D^+\operatorname{dist}(z,S)^2
\leq2(z-q)\cdot\bigl(X(\tau,z)-X(\tau,q)\bigr)
\leq C\operatorname{dist}(z,S)^2.
\]
Gronwall's inequality proves the claim. In particular, any smooth curve with opposite endpoint velocities that starts in $S$ remains in $S$ as long as it stays in the regular region, since its first endpoint velocity admits a local smooth time-dependent extension.

Moving $x$ and $y$ toward each other along their minimizing geodesic now gives $(p,p)\in S$. Fix a unit vector $v\in T_pN$ and follow $q_v(s)$ from $s=0$. As long as the segment through $p$ is uniquely minimizing and nonconjugate, its endpoint velocities are opposite and $q_v(s)$ remains in $S$.

Suppose that this property first fails at some $s_*<b$. By continuity and closedness, $q_v(s_*)\in S$ and $t(q_v(s_*))=s_*$. The segment through $p$ is therefore still minimizing. The preceding uniqueness argument and Proposition~\ref{prop:radial-curvature-rigidity} show that it is the unique minimizer and is nonconjugate. The inverse function theorem applied to $(x,w)\mapsto(x,\exp_xw)$ gives a unique smooth local branch of geodesics near this segment. By compactness of $\mathcal G$ and uniqueness at $s_*$, every minimizing segment for $q_v(s)$ lies on this branch for $s$ sufficiently close to $s_*$. The segments through $p$ also lie on this branch by continuity. They thus remain uniquely minimizing and nonconjugate for slightly larger $s$, a contradiction. This proves \eqref{eq:opposite-model-rays}, including $s=b$ by continuity.

Finally, every radial segment from $p$ of length less than $b$ extends as a minimizing segment to a greater length. Hence $\exp_p$ gives polar coordinates on $B(p,b)$. For $0<s<b$, the unique mark over $q_v(s)$ belongs to $\operatorname{supp}\Pi$. Proposition~\ref{prop:radial-curvature-rigidity} and the radial Jacobi equation give the polar metric
\[
g=ds^2+\operatorname{sn}_\kappa(s)^2g_{\mathbb S^{n-1}},
\]
which proves the assertion.
\end{proof}

We now complete the equality characterization in Theorem~\ref{thm:intro-comparison}. The local rigidity lemma gives constant sectional curvature, while the behavior of opposite geodesics at the diameter determines the possible quotients of the model space.

\begin{theorem}\label{thm:two-point-rigidity}
Under the assumptions of Theorem~\ref{thm:intro-comparison}, the following conditions are equivalent.
\begin{enumerate}
\item[\textup{(i)}] $V=\Theta_\Pi V_\kappa(R)$.
\item[\textup{(ii)}] $\Pi\{r<u\}=V_\kappa(u/2)/V_\kappa(R)$ for some $0<u<D$.
\item[\textup{(iii)}] $\kappa>0$ and $(N,g)$ is isometric to the round sphere or the standard real projective space of sectional curvature $\kappa$.
\end{enumerate}
In either model, equality holds in \eqref{eq:volume-diameter-density} and at every radius in \eqref{eq:two-point-volume-comparison} for every limiting occupation measure.
\end{theorem}

\begin{proof}[Proof of Theorem~\ref{thm:two-point-rigidity} and Theorem~\ref{thm:intro-comparison}\textup{(iv)}]
By \eqref{eq:equality-radial-law}, \textup{(i)} implies \textup{(ii)}. Suppose that \textup{(ii)} holds. Since $\mu(\{R\})=0$, we have \eqref{eq:interval-equality} with $a=u/2$ and $b=R$. For $\Pi$-almost every mark, $0<t<R$ and its initial point belongs to the open model ball centered at its midpoint given by Lemma~\ref{lem:two-point-model-ball}. The union of these balls has full Riemannian volume by \eqref{eq:uniform-marginals}. Hence $N$ has constant sectional curvature $\kappa$ by continuity. Moreover, there exists a point $p$ for which \eqref{eq:opposite-model-rays} holds in every direction up to $R$.

Write $N=M_\kappa^n/\Gamma$, where $M_\kappa^n$ is the simply connected space form and $\Gamma$ acts freely and properly discontinuously. Lift $p$ to $\tilde p$ and put $x_v=\exp_{\tilde p}(-Rv)$ and $y_v=\exp_{\tilde p}(Rv)$ for each unit vector $v\in T_{\tilde p}M_\kappa^n$. By \eqref{eq:opposite-model-rays},
\begin{equation}\label{eq:diametral-deck-bound}
d(x_v,g y_v)\geq D=d(x_v,y_v),\qquad g\in\Gamma.
\end{equation}
If $\kappa>0$ and $D=\pi/\sqrt\kappa$, every $g y_v$ must be the unique antipode of $x_v$. Freeness then implies that $\Gamma$ is trivial.

In all remaining cases, the segment from $x_v$ to $y_v$ is nonconjugate. Its projection cannot extend as a minimizing segment beyond its endpoint, by the definition of diameter. The cut point alternative therefore gives a second minimizing segment. Lifting it from $x_v$ and using uniqueness of the minimizing segment upstairs, we obtain some $g\neq1$ such that
\begin{equation}\label{eq:diametral-deck-equality}
d(x_v,g y_v)=D.
\end{equation}
Only finitely many such $g$ can occur, since $d(\tilde p,g\tilde p)\leq2R+D$. Their closed equality sets cover the unit sphere, so one has nonempty interior. For this fixed $g\neq1$, equality holds for every $v$ by real analyticity and connectedness of $\mathbb S^{n-1}$. Here one may use the squared Euclidean distance or the ambient inner product in the spherical and hyperboloid models.

In the Euclidean case, take $\tilde p=0$ and write $g(z)=Uz+c$ with $U$ orthogonal. Comparing $|R(I+U)v+c|^2$ at $v$ and $-v$ gives $(I+U)^Tc=0$. Thus $Uc=-c$, and $g$ fixes $c/2$, contradicting freeness.

For nonzero curvature, rescale to curvature $1$ or $-1$, retaining $R,D$ for the rescaled lengths. In the corresponding ambient space write
\[
x_v=C\tilde p-Lv,\qquad y_v=C\tilde p+Lv,
\]
where $(C,L)=(\cos R,\sin R)$ or $(\cosh R,\sinh R)$, respectively. Since $CL\neq0$, comparing $\langle x_v,g y_v\rangle$ at $v$ and $-v$ gives
$\langle g^{-1}\tilde p-g\tilde p,v\rangle=0$
for every tangent vector $v$. The difference is also orthogonal to $\tilde p$, so $g^{-1}\tilde p=g\tilde p$. Freeness implies $g^2=1$.

A hyperbolic involution fixes the midpoint between a point and its image, which is impossible. A free orthogonal involution of the sphere is necessarily $-I$. Equation~\eqref{eq:diametral-deck-equality} then gives $D=\pi-D$, hence $D=\pi/2$.

For every $h\in\Gamma$, both $h$ and $-h$ belong to $\Gamma$. The distances from $x_v$ to $h y_v$ and $-h y_v$ are at least $\pi/2$ by \eqref{eq:diametral-deck-bound} and sum to $\pi$. Thus every $h$ satisfies \eqref{eq:diametral-deck-equality} for all $v$. The same argument forces every nonidentity $h$ to equal $-I$. Consequently, $\Gamma=\{I,-I\}$, proving \textup{(iii)}.

Conversely, on either standard model, all pairs with $0<t<R$ are regular. Let $E_1=T,E_2,\ldots,E_n$ be a parallel orthonormal frame along the unit-speed minimizing segment parametrized on $[-t,t]$. The transverse Jacobi fields associated with opposite endpoint displacements are
\[
Y_i(s)=-\frac{\operatorname{sn}_\kappa(s)}{\operatorname{sn}_\kappa(t)}E_i(s),
\qquad 2\leq i\leq n.
\]
The second variation formula gives
$\operatorname{Hess}t(V_i,V_i)=\tfrac12[\langle\nabla_TY_i,Y_i\rangle]_{-t}^t=c_\kappa(t)$
for $i\geq2$, while the longitudinal second derivative vanishes. Hence $\mathcal Lt=w'/w$ and $\sum_i(dt(V_i))^2=1$.

For arbitrary $\phi\in C_c^\infty(0,R)$, choose $\psi'=\phi/w$. The function $\psi\circ t$ is smooth since it is constant near both exceptional levels. Applying \eqref{eq:balance} gives
\[
0=\int_{\mathcal G}\mathcal L(\psi\circ t)\,d\Pi
=\int_0^R\phi'(s)m(s)\,ds.
\]
Thus $m$ is constant, and \eqref{eq:equality-radial-law} proves \textup{(i)} and equality at every radius.
\end{proof}

\begin{remark}
The construction above requires neither convergence of the underlying stochastic processes nor uniqueness of the limiting occupation measure. Theorem~\ref{thm:intro-comparison} holds for every such measure, although its joint endpoint distribution and midpoint distribution may depend on the initial data. For instance, on a flat torus $\mathbb R^n/\Gamma$, the opposite walk preserves $x+y$ modulo $\Gamma$. For a fixed initial pair $(x_0,y_0)$, the midpoint distribution is uniform on the $2^n$ solutions of $2p=x_0+y_0$. Indeed, the uniform first marginal determines the joint endpoint distribution, which is invariant under simultaneous translation by any element of order two. The minimizing segment is unique almost everywhere, and these translations act transitively on the possible midpoints. A more detailed study of limiting occupation measures and their associated diagonal measures will be undertaken in a forthcoming paper.
\end{remark}

\section{The Green function representation of the diagonal density}
\label{sec:green}

The volume estimate \eqref{eq:volume-diameter-density} reduces the isodiametric problem to bounding the diagonal density $\Theta_\Pi$. In this section we prove Theorem~\ref{thm:intro-green} by applying the balance identity to a heat kernel regularization of the Green function. The key observation is that synchronous variations allow us to isolate the singular contribution of the heat kernel near the diagonal.

Let $G$ be the normalized Green function of $N$, characterized by
\begin{equation*}
-\Delta_xG(x,y)=\delta_y-\frac1V,\qquad
\int_N G(x,y)\,d\operatorname{vol}(x)=0.
\end{equation*}
For a nonconstant marked minimizing geodesic $\gamma$ from $x$ to $y$, put
\begin{equation}\label{eq:green-trace}
\mathcal Q(\gamma)=\operatorname{tr}_{P}\nabla^2_{xy}G(x,y)
=\sum_{i=1}^n\operatorname{Hess}_{N\times N}G((e_i,0),(0,Pe_i)),
\end{equation}
where $P=P_\gamma$ and $e_1,\ldots,e_n$ is any orthonormal basis of $T_xN$. The Hessian is taken before contraction with $P$. Thus \eqref{eq:green-trace} is well defined even at a cut pair, where its value may depend on the mark.

Fix a limiting occupation measure $\Pi$ of the opposite walk. No prescribed curvature bound is needed in this section. Indeed, a closed manifold admits a Ricci lower bound, so Proposition~\ref{prop:radial-density} and \eqref{eq:diagonal-density-m0} give
\begin{equation}\label{eq:green-radial-law}
d(t_\#\Pi)(u)=\frac{n\omega_n\Theta_\Pi}{V}\,u^{n-1}(1+O(u^2))\,du
\qquad\text{as }u\downarrow0.
\end{equation}
By Proposition~\ref{prop:no-distance-atoms}, constant geodesics have zero $\Pi$-measure.

Let $H_s(x,y)$ be the heat kernel of $e^{s\Delta}$ with respect to Riemannian volume. For $\tau>0$ define
\begin{equation}\label{eq:regularized-green}
G_\tau(x,y)=\int_\tau^\infty\left(H_s(x,y)-\frac1V\right)ds.
\end{equation}
Then $G_\tau$ is smooth and symmetric, $\Delta_xG_\tau=\Delta_yG_\tau=V^{-1}-H_\tau$, and $G_\tau\to G$ smoothly on compact subsets off the diagonal. We use here the heat equation and the spectral gap, which gives exponential decay of $H_s-V^{-1}$ in every $C^k$ norm as $s\to\infty$. The short-time estimates recalled below justify differentiation off the diagonal.

By \eqref{eq:opposite-mixed} and the balance identity \eqref{eq:balance},
\begin{equation}\label{eq:green-balance}
\int_{\mathcal G}\left(H_\tau+\operatorname{tr}_P\nabla^2_{xy}G_\tau\right)d\Pi=\frac1V.
\end{equation}
Although the mixed trace converges to $\mathcal Q$ off the diagonal, it contains a term concentrating on the diagonal. On a flat torus, translation invariance gives $G_\tau(x,y)=F_\tau(x-y)$, so $\operatorname{tr}_P\nabla^2_{xy}G_\tau=-\Delta_xG_\tau=H_\tau-1/V$. This suggests subtracting one copy of $H_\tau$ in general. To analyze the remainder, consider the synchronous directions $W_i=(e_i,Pe_i)$ and the corresponding operator
\begin{equation}\label{eq:synchronous-operator}
\mathcal L_+f=\sum_{i=1}^n\operatorname{Hess}_{N\times N}f(W_i,W_i)
=\Delta_xf+\Delta_yf+2\operatorname{tr}_P\nabla^2_{xy}f.
\end{equation}
Applying \eqref{eq:synchronous-operator} to the regularized Green function $G_\tau$ and using the heat equation, we obtain
\[
\begin{aligned}
\mathcal L_+G_\tau
&=\Delta_xG_\tau+\Delta_yG_\tau
+2\operatorname{tr}_P\nabla^2_{xy}G_\tau\\
&=2\left(\frac1V-H_\tau\right)
+2\operatorname{tr}_P\nabla^2_{xy}G_\tau.
\end{aligned}
\]
Rearranging gives
\[
\operatorname{tr}_P\nabla^2_{xy}G_\tau-H_\tau
=-\frac1V+\frac12\mathcal L_+G_\tau.
\]
On the other hand, differentiating the heat representation \eqref{eq:regularized-green} yields
\[
\mathcal L_+G_\tau
=\int_\tau^\infty\mathcal L_+H_s\,ds.
\]
Consequently,
\begin{equation}\label{eq:regularized-trace}
\mathcal R_\tau:=\operatorname{tr}_P\nabla^2_{xy}G_\tau-H_\tau
=-\frac1V+\frac12\int_\tau^\infty\mathcal L_+H_s\,ds.
\end{equation}
The advantage of this expression is that synchronous displacements preserve the distance to first order along every short minimizing segment.

We recall the heat kernel estimates used below. Fix $0<r_0<\operatorname{inj}(N)$ and write $r=d(x,y)=2t$. On $\{r\leq r_0\}$ we have
\begin{equation}\label{eq:heat-parametrix}
H_s(x,y)=k_s(r)a_s(x,y),\qquad
k_s(r)=(4\pi s)^{-n/2}e^{-r^2/(4s)},\qquad
a_s=a_0+O_{C^2}(s)
\end{equation}
as $s\downarrow0$. The coefficient $a_0$ is smooth and symmetric, with $a_0(p,p)=1$. On $\{r\geq r_0\}$ the heat kernel and its derivatives of any fixed order are $O(e^{-c/s})$ for some $c>0$. For the differentiated expansion and the global Gaussian estimates, see \cite[Theorems~1.1 and~3.5]{Ludewig}. All estimates below are uniform on the indicated sets for the fixed metric $g$.

The following lemma provides the two estimates needed to pass to the limit in the regularized Green function identity. The first relates the concentration of the heat kernel near the diagonal to the diagonal density of the limiting occupation measure. The second gives a uniform $L^1(\Pi)$ bound for $\mathcal L_+H_s$ as $s\downarrow0$, which allows us to integrate the synchronous second derivatives in time down to zero.

\begin{lemma}\label{lem:green-heat-estimates}
As $s\downarrow0$,
\begin{equation}\label{eq:green-heat-estimates}
\int_{\mathcal G}H_s\,d\Pi=\frac{\Theta_\Pi}{2^nV}+O(s),
\qquad
\int_{\mathcal G}|\mathcal L_+H_s|\,d\Pi=O(1).
\end{equation}
\end{lemma}

\begin{proof}
Write $r=d(x,y)=2t$. Fix $\delta>0$ sufficiently small so that $2\delta<r_0$ and the radial expansion \eqref{eq:green-radial-law} holds on $(0,\delta)$. We decompose the space of marked minimizing geodesics as
\[
\mathcal G=\{t=0\}\cup\{0<t<\delta\}\cup\{t\geq\delta\}.
\]
By Proposition~\ref{prop:no-distance-atoms}, the diagonal has zero $\Pi$-measure. Since the heat kernel concentrates near the diagonal as $s\downarrow0$, the behavior of the half-distance distribution near zero determines the limit of the heat kernel integral. We first estimate the contribution away from the diagonal and then treat the two integrals on $\{0<t<\delta\}$.

On $\{t\geq\delta\}$, we have $d(x,y)\geq2\delta$. The off-diagonal Gaussian estimates for the heat kernel and its derivatives give
\[
|H_s(x,y)|+|\nabla^2 H_s(x,y)|\leq Ce^{-c/s}
\]
for some constants $C,c>0$. Since parallel transport is an isometry, $|W_i|^2=2$, and hence
\[
|\mathcal L_+H_s|
\leq\sum_{i=1}^n|\nabla^2 H_s|\,|W_i|^2
\leq 2n|\nabla^2 H_s|.
\]
As $\Pi$ is a probability measure, it follows that
\[
\int_{\{t\geq\delta\}}
\left(H_s+|\mathcal L_+H_s|\right)d\Pi
=O(e^{-c/s}).
\]
This estimate also applies at cut pairs, since the Hessian of the heat kernel is taken before contraction with the marked parallel transport.

In midpoint coordinates $\gamma=(p,z)$, we have
\[
x=\exp_p(-z),\qquad y=\exp_p(z),\qquad t=|z|.
\]
Interchanging the endpoints sends $z$ to $-z$. Since $a_0$ is symmetric and $a_0(p,p)=1$, its expansion in the variable $z$ has no linear term. Thus \eqref{eq:heat-parametrix} gives, uniformly for $t<\delta$,
\[
a_s(x,y)=1+O(t^2+s),\qquad
H_s(x,y)=\frac{e^{-t^2/s}}{(4\pi s)^{n/2}}
\left(1+O(t^2+s)\right).
\]

The leading term depends only on the half-distance $t$. We may therefore integrate it against the pushforward measure $\mu=t_\#\Pi$. By \eqref{eq:green-radial-law},
\[
d\mu(u)=\frac{n\omega_n\Theta_\Pi}{V}
u^{n-1}(1+O(u^2))\,du
\qquad (0<u<\delta).
\]
Since the error in the heat kernel expansion is uniform in the midpoint and the direction, we obtain
\[
\begin{aligned}
\int_{\{t<\delta\}}H_s\,d\Pi
&=\frac{1}{(4\pi s)^{n/2}}
\int_0^\delta e^{-u^2/s}\,d\mu(u)+O(s)\\
&=\frac{n\omega_n\Theta_\Pi}{V(4\pi s)^{n/2}}
\int_0^\delta e^{-u^2/s}u^{n-1}\,du+O(s).
\end{aligned}
\]
Indeed, the errors from both expansions are bounded by a constant times
\[
s^{-n/2}\int_0^\delta
e^{-u^2/s}(u^2+s)u^{n-1}\,du
=s\int_0^{\delta/\sqrt{s}}
e^{-v^2}(v^2+1)v^{n-1}\,dv
=O(s),
\]
where we have used $u=\sqrt{s}\,v$.

Extending the upper limit of the leading integral to infinity introduces only an exponentially small error. Using
\[
\int_0^\infty e^{-u^2/s}u^{n-1}\,du
=\frac{s^{n/2}}2\Gamma\left(\frac n2\right),
\qquad
n\omega_n=\frac{2\pi^{n/2}}{\Gamma(n/2)},
\]
we conclude that
\[
\begin{aligned}
\int_{\mathcal G}H_s\,d\Pi
&=\frac{n\omega_n\Theta_\Pi}{V(4\pi s)^{n/2}}
\frac{s^{n/2}}2\Gamma\left(\frac n2\right)+O(s)\\
&=\frac{\Theta_\Pi}{2^nV}+O(s).
\end{aligned}
\]

A direct application of the Gaussian estimates for second derivatives would give an upper bound of order $s^{-n/2-1}$ near the diagonal. After integration against $\Pi$, this would yield only an $O(s^{-1})$ bound, which is not integrable in time at zero. We therefore exploit the geometry of the synchronous directions to recover the missing factor of $s$.

The key observation is that synchronous variations preserve the distance to first order. Indeed, for $0<r<2\delta$, the first variation formula gives
\[
dr(W_i)
=-\langle e_i,\tau_x\rangle
+\langle Pe_i,\tau_y\rangle=0,
\]
since $P\tau_x=\tau_y$. In particular, $d(r^2)(W_i)=0$.

We next claim that
\[
\mathcal L_+r^2=O(r^2).
\]
To see this, note that $r^2$ and the parallel transport along the unique short minimizing segment are smooth near the diagonal. Moreover, $\mathcal L_+r^2$ is invariant under interchange of the endpoints and is therefore even in $z$ in midpoint coordinates. At $z=0$, we have $P=\operatorname{Id}$ and $W_i=(e_i,e_i)$. These vectors are tangent to the totally geodesic diagonal, on which $r^2$ vanishes identically. Consequently,
\[
\left.\mathcal L_+r^2\right|_{z=0}=0.
\]
The claimed estimate now follows from Taylor expansion in $z$ and the identity $r=2|z|$.

Put $\rho=r^2$. Differentiating the Gaussian factor $k_s(r)=(4\pi s)^{-n/2}e^{-\rho/(4s)}$ gives
\[
dk_s(W_i)=-\frac{k_s}{4s}\,d\rho(W_i)=0
\]
and
\[
\mathcal L_+k_s
=k_s\left(
\frac{1}{16s^2}\sum_{i=1}^n(d\rho(W_i))^2
-\frac{1}{4s}\mathcal L_+\rho
\right)
=-\frac{k_s}{4s}\mathcal L_+r^2.
\]
Applying the product rule to $H_s=k_sa_s$, we obtain
\[
\mathcal L_+H_s
=a_s\mathcal L_+k_s+k_s\mathcal L_+a_s
+2\sum_{i=1}^n dk_s(W_i)\,da_s(W_i).
\]
The mixed term vanishes, and hence
\begin{equation*}
\mathcal L_+H_s
=k_s(r)\left(\mathcal L_+a_s
-\frac{a_s}{4s}\mathcal L_+r^2\right).
\end{equation*}
Since $a_s$ is uniformly bounded in $C^2$, the estimate $\mathcal L_+r^2=O(r^2)$ yields
\[
|\mathcal L_+H_s|
\leq Ck_s(r)\left(1+\frac{r^2}{s}\right)
\leq Cs^{-n/2}e^{-r^2/(8s)}.
\]
Thus the synchronous second derivatives satisfy a Gaussian bound of the same order in $s$ as the heat kernel itself.

Finally, using $r=2t$ and \eqref{eq:green-radial-law} once more, we find
\[
\begin{aligned}
\int_{\{t<\delta\}}|\mathcal L_+H_s|\,d\Pi
&\leq Cs^{-n/2}
\int_0^\delta e^{-u^2/(2s)}u^{n-1}\,du\\
&\leq C\int_0^\infty e^{-v^2/2}v^{n-1}\,dv=O(1).
\end{aligned}
\]
Combining this with the estimate away from the diagonal proves the second assertion in \eqref{eq:green-heat-estimates}.
\end{proof}

\begin{proof}[Proof of Theorem~\ref{thm:intro-green}]
By Lemma~\ref{lem:green-heat-estimates} and exponential decay at large times,
\[
\int_0^\infty\int_{\mathcal G}|\mathcal L_+H_s|\,d\Pi\,ds<\infty.
\]
For each nonconstant mark, \eqref{eq:regularized-trace} converges pointwise to
\begin{equation*}
\mathcal Q(\gamma)=-\frac1V+\frac12\int_0^\infty\mathcal L_+H_s(\gamma)\,ds.
\end{equation*}
Consequently $\mathcal Q\in L^1(\mathcal G,\Pi)$ and
\[
\|\mathcal R_\tau-\mathcal Q\|_{L^1(\Pi)}
\leq\frac12\int_0^\tau\int_{\mathcal G}|\mathcal L_+H_s|\,d\Pi\,ds=O(\tau).
\]
Writing \eqref{eq:green-balance} as $2\int H_\tau\,d\Pi+\int\mathcal R_\tau\,d\Pi=1/V$ and letting $\tau\downarrow0$ now gives
\begin{equation}\label{eq:green-representation}
\Theta_\Pi=2^{n-1}\left(1-V\int_{\mathcal G}\mathcal Q\,d\Pi\right).
\end{equation}
\end{proof}

\section{Hodge theory and isodiametric inequalities}
\label{sec:hodge}

Theorem~\ref{thm:intro-green} expresses the diagonal density in terms of the mixed Hessian trace $\mathcal Q$ of the Green function. We now identify this trace with a trace of the harmonic projection on one-forms under a geometric hypothesis on $T^*N$. We then classify the manifolds satisfying this hypothesis and prove Theorem~\ref{thm:intro-isodiametric}.

\subsection{The harmonic projection and the diagonal density}

We say that $(N,g)$ satisfies the \emph{parallel endomorphism hypothesis} if $T^*N$ admits globally defined parallel endomorphisms $A_0=\operatorname{Id},A_1,\ldots,A_\ell$, with $A_a^*=-A_a$ for $a\geq1$, such that
\begin{equation}\label{eq:parallel-endomorphisms}
\sum_{a=0}^{\ell}(A_a\xi)\otimes(A_a\xi)=|\xi|^2\operatorname{Id}
\qquad\text{for every }\xi\in T_p^*N,\quad p\in N.
\end{equation}
Here $A_a^*$ denotes the metric adjoint and $(\eta\otimes\eta)\zeta=\langle\eta,\zeta\rangle\eta$. Taking the image and the trace in \eqref{eq:parallel-endomorphisms}, respectively, and polarizing the trace identity, we obtain
\begin{equation}\label{eq:parallel-spanning}
\operatorname{span}\{A_a\xi:0\leq a\leq\ell\}=T_p^*N\quad(\xi\neq0),
\qquad \sum_{a=0}^{\ell}A_a^*A_a=n\operatorname{Id}.
\end{equation}

Let $\Delta_0=d^*d=-\Delta$ and $\Delta_1=dd^*+d^*d$ be the nonnegative Hodge Laplacians on functions and one-forms. Write $\mathsf G$ for the inverse of $\Delta_0$ on mean-zero functions, extended by zero on constants. Its kernel with respect to Riemannian volume is the Green function $G$ of Section~\ref{sec:green}. Denote by $\mathsf H$ the orthogonal projection onto harmonic one-forms.

\begin{lemma}\label{lem:hodge-resolution}
Under the parallel endomorphism hypothesis, the following identities hold on smooth one-forms.
\begin{equation}\label{eq:hodge-resolution}
\Delta_1=\sum_{a=0}^{\ell}A_a dd^*A_a^*,\qquad
\operatorname{Id}-\mathsf H=\sum_{a=0}^{\ell}A_a d\mathsf G d^*A_a^*.
\end{equation}
\end{lemma}

\begin{proof}
We first prove the decomposition of the Hodge Laplacian. Put
\[
Q=\sum_a A_a dd^*A_a^*.
\]
Recall that the principal symbols of $\Delta_1$ and $dd^*$ at a covector $\xi$ are respectively $|\xi|^2\operatorname{Id}$ and $\xi\otimes\xi$. Thus, by \eqref{eq:parallel-endomorphisms},
\[
\begin{aligned}
\sigma_2(Q)(\xi)
&=\sum_a A_a(\xi\otimes\xi)A_a^*\\
&=\sum_a(A_a\xi)\otimes(A_a\xi)\\
&=|\xi|^2\operatorname{Id}
=\sigma_2(\Delta_1)(\xi).
\end{aligned}
\]
It follows that $\Delta_1-Q$ has order at most one. At an arbitrary point, choose normal coordinates and a synchronous orthonormal frame. The first-order coefficients of both operators vanish at this point, since the connection coefficients vanish there and the endomorphisms $A_a$ are parallel. Hence
\[
B_0:=\Delta_1-Q
\]
is a zero-order operator, that is, a bundle endomorphism.

It therefore suffices to verify that $B_0$ annihilates every exact one-form. For $a\geq1$, parallelism and skew-adjointness give
\[
d^*(A_a^*df)
=-\sum_{i=1}^n
\langle A_a^*(\nabla_{e_i}df),e_i^\flat\rangle
=0,
\]
where the last equality follows from the contraction of a skew-symmetric endomorphism with the symmetric Hessian of $f$. Since $A_0=\operatorname{Id}$, we obtain
\[
Q(df)=dd^*df=\Delta_1(df),
\]
where we have used $d^2f=0$. Thus $B_0(df)=0$ for every smooth function $f$. As $df$ can take any prescribed value at a given point, we conclude that $B_0=0$.

We next verify that each $A_a$ commutes with $\Delta_1$. Identify tangent and cotangent spaces by the metric. For $a\geq1$, the maps $U_s=\exp(sA_a)$ are parallel and orthogonal, and therefore commute with each curvature endomorphism. Writing $\operatorname{Rm}(X,Y,Z,W)=\langle\operatorname{Rm}(X,Y)Z,W\rangle$, we have
\[
\operatorname{Rm}(X,Y,U_sZ,U_sW)=\operatorname{Rm}(X,Y,Z,W).
\]
The pair symmetry of the curvature tensor gives the same invariance in the first two slots. Contracting in an orthonormal frame yields $\operatorname{Ric}(U_sX,U_sY)=\operatorname{Ric}(X,Y)$. Differentiating at $s=0$ shows that $A_a$ commutes with the Ricci endomorphism. The Weitzenb\"ock formula $\Delta_1=\nabla^*\nabla+\operatorname{Ric}$ and parallelism now give $[\Delta_1,A_a]=0$.

Denote the second sum in \eqref{eq:hodge-resolution} by $B$. Since $\Delta_1d=d\Delta_0$ and $d^*A_a^*\alpha$ has mean zero, the first identity gives
\[
\Delta_1B\alpha=\sum_a A_a d\Delta_0\mathsf G d^*A_a^*\alpha
=\sum_a A_a dd^*A_a^*\alpha=\Delta_1\alpha.
\]
Thus $\alpha-B\alpha$ is harmonic. On the other hand, $B$ is self-adjoint and annihilates harmonic one-forms, since each $A_a^*$ preserves them. Hence $B\alpha$ is orthogonal to the harmonic forms, proving $B=\operatorname{Id}-\mathsf H$.
\end{proof}

The operator $d\mathsf G d^*$ is the orthogonal projection onto exact one-forms. Its kernel off the diagonal is the mixed Hessian of $G$, which allows us to take the trace of the second identity in \eqref{eq:hodge-resolution} along a marked geodesic.

Let $\alpha_1,\ldots,\alpha_{b_1}$ be an $L^2$-orthonormal basis of real harmonic one-forms with respect to $d\operatorname{vol}$, where $b_1=b_1(N)$. For a mark $\gamma$ from $x$ to $y$, put
\begin{equation*}
H_P(\gamma)=\sum_{j=1}^{b_1}
\langle\alpha_j(x),P_\gamma^*\alpha_j(y)\rangle.
\end{equation*}
This quantity is independent of the choice of orthonormal basis.

\begin{proposition}\label{prop:hodge-green}
Under the parallel endomorphism hypothesis, every nonconstant marked minimizing geodesic satisfies
\begin{equation}\label{eq:hodge-green}
\mathcal Q(\gamma)=-\frac1n H_P(\gamma).
\end{equation}
\end{proposition}

\begin{proof}
For $x\neq y$, define $K(x,y):T_y^*N\to T_x^*N$ by $\langle K(x,y)\eta,\xi\rangle=\nabla^2_{xy}G(\xi^\sharp,\eta^\sharp)$. For any smooth one-form $\beta$ supported away from $x$, integration by parts in $y$ gives
\[
(d\mathsf G d^*\beta)(x)
=d_x\int_N G(x,y)d^*\beta(y)\,d\operatorname{vol}(y)
=\int_N K(x,y)\beta(y)\,d\operatorname{vol}(y).
\]
Comparing the smooth kernels off the diagonal in \eqref{eq:hodge-resolution} therefore yields
\begin{equation}\label{eq:hodge-kernel}
\sum_a A_a(x)K(x,y)A_a(y)^*
=-\sum_{j=1}^{b_1}\alpha_j(x)\otimes\alpha_j(y),
\end{equation}
since the kernel of the identity is supported on the diagonal.

Let $U=(P_\gamma^*)^{-1}:T_x^*N\to T_y^*N$ be parallel transport on covectors. Then $\operatorname{tr}(K(x,y)U)=\mathcal Q(\gamma)$ by \eqref{eq:green-trace}, and $A_a(y)^*U=UA_a(x)^*$ by parallelism. Composing \eqref{eq:hodge-kernel} on the right with $U$ and taking the trace, we obtain by cyclicity and \eqref{eq:parallel-spanning}
\[
-H_P(\gamma)=\operatorname{tr}\left(\sum_a A_a(x)^*A_a(x)K(x,y)U\right)
=n\mathcal Q(\gamma).
\]
This argument applies to every choice of the mark at a cut pair.
\end{proof}

\begin{proposition}\label{prop:hodge-density}
Under the parallel endomorphism hypothesis, every limiting occupation measure $\Pi$ of the opposite walk satisfies
\begin{equation}\label{eq:hodge-density}
\Theta_\Pi=2^{n-1}\left(1+\frac Vn\mathbb E_\Pi H_P\right)
\leq 2^{n-1}\left(1+\frac{b_1(N)}n\right).
\end{equation}
More precisely,
\begin{equation}\label{eq:hodge-deficit}
1+\frac{b_1(N)}n-\frac{\Theta_\Pi}{2^{n-1}}
=\frac V{2n}\sum_{j=1}^{b_1}\mathbb E_\Pi
\left|\alpha_j(x)-P_\gamma^*\alpha_j(y)\right|^2.
\end{equation}
\end{proposition}

\begin{proof}
Since $\Pi\{t=0\}=0$, the formula for $\Theta_\Pi$ follows from \eqref{eq:hodge-green} and \eqref{eq:green-representation}. By the uniform endpoint marginals \eqref{eq:uniform-marginals} and the normalization of the basis,
\[
\mathbb E_\Pi|\alpha_j(x)|^2=\mathbb E_\Pi|P_\gamma^*\alpha_j(y)|^2=\frac1V.
\]
Expanding the squares gives \eqref{eq:hodge-deficit} and hence the upper bound.
\end{proof}

By continuity, equality in the bound for $\Theta_\Pi$ holds precisely when $\alpha(x)=P_\gamma^*\alpha(y)$ for every harmonic one-form $\alpha$ and every $\gamma\in\operatorname{supp}\Pi$. In particular, equality holds if $b_1(N)=0$ or if $\operatorname{Ric}\geq0$, since in the latter case every harmonic one-form is parallel by the Bochner formula.

\subsection{Classification and isodiametric inequalities}

We now classify the closed Riemannian manifolds satisfying the parallel endomorphism hypothesis. The key point is that the spanning property \eqref{eq:parallel-spanning} imposes strong restrictions on the curvature endomorphisms and the algebra of parallel endomorphisms.

\begin{proposition}\label{prop:parallel-classification}
A closed connected Riemannian manifold of dimension $n\geq2$ satisfies the parallel endomorphism hypothesis if and only if it is an orientable Riemannian surface, a hyperk\"ahler four-manifold or a flat torus.
\end{proposition}

\begin{proof}
On an oriented surface take $A_1$ to be the Hodge star on one-forms. On a hyperk\"ahler four-manifold take the three parallel complex structures, transferred to $T^*N$ by the metric. In either case the vectors $A_a\xi$ form an orthogonal basis of equal length for $\xi\neq0$. On a flat torus choose a global parallel orthonormal coframe and take, in addition to the identity, the skew-symmetric matrices $E_{ij}-E_{ji}$ for $i<j$. Equation~\eqref{eq:parallel-endomorphisms} follows from
\[
\langle\xi,\eta\rangle^2+\sum_{i<j}(\xi_i\eta_j-\xi_j\eta_i)^2
=|\xi|^2|\eta|^2.
\]

Conversely, assume the hypothesis and identify $T^*N$ with $TN$. By \eqref{eq:parallel-spanning}, any linear map commuting with all the $A_a$ at a point and annihilating a nonzero vector must vanish. Since $\nabla A_a=0$, commuting covariant derivatives gives $[\operatorname{Rm}(X,Y),A_a]=0$ for every $a$. Thus each nonzero curvature endomorphism is invertible.

If $g$ is flat, write $N=\mathbb R^n/\Gamma$. A nonidentity deck transformation $x\mapsto Ux+c$ has no fixed point, so $I-U$ is singular. The lifted $A_a$ are constant and commute with $U$. Applying the preceding observation to $I-U$ gives $U=I$. Thus $\Gamma$ is a cocompact lattice of translations and $N$ is a flat torus.

Suppose now that $g$ is nonflat. We claim that $TN$ has no nontrivial orthogonal parallel splitting $E\oplus F$. Indeed, all curvature endomorphisms preserve both summands. For $X\in E$ and $Y\in F$, pair symmetry gives
\[
\langle\operatorname{Rm}(X,Y)Z,W\rangle
=\langle\operatorname{Rm}(Z,W)X,Y\rangle=0.
\]
The first Bianchi identity then implies that $\operatorname{Rm}(E,E)$ annihilates $F$ and $\operatorname{Rm}(F,F)$ annihilates $E$. By the invertibility property both vanish, contradicting nonflatness.

Let $\mathcal A$ be the real algebra of global parallel endomorphisms of $TN$. The kernel of a parallel endomorphism is a parallel subbundle, so every nonzero element of $\mathcal A$ is invertible. Likewise, the eigenspaces of a self-adjoint parallel endomorphism are parallel, so every such endomorphism is scalar. For fixed $0\neq v\in T_pN$, evaluation $B\mapsto B_pv$ is therefore injective on $\mathcal A$ and surjective by \eqref{eq:parallel-spanning}. Thus $\dim_{\mathbb R}\mathcal A=n$.

Write $\mathcal A=\mathbb R\operatorname{Id}\oplus\mathcal A_-$, where $\mathcal A_-$ consists of the skew-adjoint elements. For $B,C\in\mathcal A_-$, the endomorphism $BC+CB$ is self-adjoint. Taking its trace gives
\[
BC+CB=-2\langle B,C\rangle_{\mathcal A}\operatorname{Id},
\qquad \langle B,C\rangle_{\mathcal A}=-\frac1n\operatorname{tr}(BC).
\]
If $\dim\mathcal A_-=1$, then $n=2$ and a unit generator defines a parallel orthogonal complex structure, hence an orientation. Otherwise choose orthonormal $I,J\in\mathcal A_-$. Then $I^2=J^2=-\operatorname{Id}$ and $IJ=-JI$. Thus $K=IJ$ is a third unit skew-adjoint element orthogonal to $I,J$. Any element orthogonal to $I,J,K$ in $\mathcal A_-$ would anticommute with all three and commute with $K=IJ$, hence would vanish. It follows that $n=4$, and the parallel quaternionic triple $I,J,K$ makes $g$ hyperk\"ahler.
\end{proof}

Under the parallel endomorphism hypothesis, if $\operatorname{Ric}\geq0$ and $b_1(N)>0$, a nonzero harmonic one-form $\alpha$ is parallel and nowhere zero. By \eqref{eq:parallel-spanning}, the parallel forms $A_a\alpha$ span every cotangent space. Choosing a basis at one point thus gives a global parallel coframe, so $g$ is flat and $N$ is a flat torus. Consequently, for $\operatorname{Ric}\geq0$,
\begin{equation}\label{eq:density-dichotomy}
\Theta_\Pi=
\begin{cases}
2^{n-1},& b_1(N)=0,\\
2^n,& (N,g)\text{ is a flat torus}.
\end{cases}
\end{equation}

\begin{remark}
For a flat torus $T^n=\mathbb R^n/\Lambda$, the volume is the covolume of $\Lambda$ and the diameter is its covering radius $\mu(\Lambda)$. Thus determining the optimal isodiametric constant for flat tori is equivalent to finding the least lattice covering density in $\mathbb R^n$. More precisely,
\[
  C_n^{\mathrm{flat}}:=\sup_{g\ \mathrm{flat}}
  \frac{\operatorname{vol}(T^n,g)}{\operatorname{diam}(T^n,g)^n}
  =\frac{\omega_n}{\vartheta_n^{\mathrm{L}}},\qquad
  \vartheta_n^{\mathrm{L}}:=\inf_{\Lambda}
  \frac{\omega_n\mu(\Lambda)^n}{\operatorname{covol}(\Lambda)},
\]
where $\vartheta_n^{\mathrm L}$ denotes this density. For $2\leq n\leq5$, the dual root lattice $A_n^*$ is the unique optimizer up to similarity, and
\[
  C_n^{\mathrm{flat}}=\frac{1}{\sqrt{n+1}}
  \left(\frac{12(n+1)}{n(n+2)}\right)^{n/2}
\]
by the classical results surveyed in \cite[Section~3]{SchuermannVallentin2006}. In dimension six, Garber~\cite[Theorem~1.2]{Garber2026} proved that the Vallentin lattice $\mathsf L_6^c$ is the unique optimizer up to similarity, giving $C_6^{\mathrm{flat}}\approx 2.096605$. The problem remains open for $n\geq7$.
\end{remark}

\begin{proof}[Proof of Theorem~\ref{thm:intro-isodiametric}]
By Proposition~\ref{prop:parallel-classification}, both classes in the theorem satisfy the parallel endomorphism hypothesis. Combining \eqref{eq:volume-diameter-density} with \eqref{eq:hodge-density} gives, whenever $\operatorname{Ric}\geq(n-1)\kappa g$,
\begin{equation}\label{eq:betti-volume}
V\leq\Theta_\Pi V_\kappa(D/2)
\leq 2^{n-1}\left(1+\frac{b_1(N)}n\right)V_\kappa(D/2).
\end{equation}
The two inequalities in \eqref{eq:betti-volume} give separate contributions to the deficit. Put $M_\Pi=\sum_{j=1}^{b_1}\mathbb E_\Pi|\alpha_j(x)-P_\gamma^*\alpha_j(y)|^2$. Combining \eqref{eq:normalized-volume-deficit} and \eqref{eq:hodge-deficit} gives
\begin{equation}\label{eq:isodiametric-deficit}
\frac{2^{n-1}(1+b_1/n)V_\kappa(R)}{V}-1
=\mathcal E_\kappa(\Pi)+\frac{2^{n-2}V_\kappa(R)}{n}M_\Pi.
\end{equation}
The first term is the geometric deficit in Proposition~\ref{prop:volume-deficit}. The second measures the failure of harmonic one-forms to agree under parallel transport along the marked geodesics. Both terms are nonnegative.

\emph{Surfaces.}
For an oriented surface of genus $\mathfrak g$, we have $\operatorname{Ric}=Kg$ and $b_1(N)=2\mathfrak g$. Thus $K\geq\kappa$ implies
\[
V\leq2(1+\mathfrak g)V_\kappa(D/2).
\]
By \eqref{eq:isodiametric-deficit}, equality forces $\mathcal E_\kappa(\Pi)=0$. By Theorem~\ref{thm:two-point-rigidity} and orientability, the only possibility is the round sphere of curvature $\kappa>0$. Conversely, on that sphere $b_1=0$ and both inequalities are equalities. In particular, for a smooth two-sphere with $K\geq0$, we have $\Theta_\Pi=2$ and $V<\pi D^2/2$.

\emph{Hyperk\"ahler four-manifolds.}
Let $(N^4,g)$ be nonflat and hyperk\"ahler. Since the holonomy group of a hyperk\"ahler four-manifold is contained in $\operatorname{Sp}(1)=\operatorname{SU}(2)$, the metric is Ricci-flat. Since $N$ is nonflat, \eqref{eq:density-dichotomy} gives $\Theta_\Pi=8$. Theorem~\ref{thm:two-point-rigidity} excludes equality for $\kappa=0$, giving
\[
V<8V_0(D/2)=8\omega_4(D/2)^4=\frac{\pi^2}{4}D^4.
\]
The compact nonflat hyperk\"ahler four-manifolds are K3 surfaces \cite[\S1.3]{Joyce1996}. Conversely, the smooth manifold underlying a K3 surface has Euler characteristic $\chi=24$ and signature $\tau=-16$ in the complex orientation. Thus $2\chi+3\tau=0$. By the equality case of the Hitchin--Thorpe inequality \cite[Theorem~1]{Hitchin1974}, every Ricci-flat metric on this manifold is locally hyperk\"ahler. Since the manifold is simply connected, the full and restricted holonomy groups coincide, so the metric is globally hyperk\"ahler. It cannot be flat since $\chi\neq0$. This completes the proof.
\end{proof}

\medskip
\noindent\textbf{AI usage statement.}
The main idea of this work emerged from extensive discussions with ChatGPT in an effort to understand Tseng's result on Alexandrov's conjecture \cite{Tseng}. ChatGPT was also used in developing the mathematical arguments and in preparing and revising the manuscript. The authors independently reviewed and verified all mathematical statements and proofs and take full responsibility for the final manuscript.

\end{document}